\documentclass[letterpaper,11pt]{article}
\usepackage{amsmath,amssymb,amsfonts,amsthm,booktabs,graphicx,microtype,xcolor,hyperref,placeins}
\hypersetup{colorlinks=true,linkcolor=black,citecolor=black,filecolor=black,urlcolor=black}

\numberwithin{equation}{section}
\newtheorem{theorem}{Theorem}[section]
\newtheorem{lemma}[theorem]{Lemma}
\newtheorem{proposition}[theorem]{Proposition}
\newtheorem{corollary}[theorem]{Corollary}
\theoremstyle{definition}

\theoremstyle{remark}

\newcommand{\E}{\mathbb E}
\newcommand{\Pp}{\mathbb P}
\newcommand{\R}{\mathbb R}
\newcommand{\ind}{\mathbf 1}

\DeclareMathOperator{\Var}{Var}
\DeclareMathOperator{\Cov}{Cov}

\DeclareMathOperator{\Exp}{Exp}

\renewcommand{\ge}{\geqslant}
\renewcommand{\le}{\leqslant}
\renewcommand{\geq}{\geqslant}

\title{\vspace{-1.5cm}{\bf Sharp Chebyshev inequalities\\ for log-concave densities and distribution functions}}

\author{Bogdan Grechuk\thanks{School of Computing and Mathematical Sciences, University of Leicester, LE1 7RH, UK; bg83@leicester.ac.uk .} \and Michael Zabarankin\thanks{Department of Mathematical Sciences, Stevens Institute of Technology, Castle Point on Hudson, Hoboken, NJ 07030.}}
\date{}
\hypersetup{pdftitle={Sharp Chebyshev inequalities for log-concave densities and distribution functions}, pdfauthor={Bogdan Grechuk, Michael Zabarankin},pdfsubject={Sharp probability inequalities; log-concavity; computer-assisted proof}}

\begin{document}
\maketitle
\begin{abstract}
We establish the sharp two-sided Chebyshev inequality for random variables with log-concave densities. Its optimal bound is the maximum of the known one-sided bound for standardized truncated exponentials and the known two-sided bound for symmetric truncated exponentials. Both bounds are explicit one-dimensional maxima, and the inequality is attained at every threshold. 
For a broader class of log-concave cumulative distribution functions, distinct sharp lower-tail and upper-tail inequalities are presented and a polygonal quantile comparison reduces the sharp two-sided inequality to optimization with at most two parameters, for both unequal and equal deviations. Finally, for arbitrary unimodal distributions and arbitrary positive threshold, an explicit sharp two-sided inequality is proved over its full range; the classical Vysochanski\u\i--Petunin inequality covers $a\ge\sqrt{8/3}$. A minimum-cost blending application gives an exact second-order cone reformulation of a centered two-sided chance constraint and illustrates the improvement over separate one-sided inequalities.
\end{abstract}

\textbf{Keywords:} Chebyshev inequality, log-concave density, log-concave CDF, extremal probability, interval arithmetic.

\textbf{Mathematics Subject Classification (2020):} 60E15, 60E05.

\section{Introduction}

For a random variable (r.v.) $X$ with mean $\mu$ and variance $\sigma^2\in(0,\infty)$, the ordinary (two-sided) Chebyshev and one-sided Chebyshev--Cantelli inequalities are given by
\begin{equation}\label{eq:classical}
 \Pp(|X-\mu|\ge a\sigma)\le\min\left\{1,a^{-2}\right\},\qquad  \Pp(X-\mu\ge a\sigma)\le\frac{1}{1+a^2},\quad a>0.
\end{equation}
Both inequalities are sharp under the first two moment constraints. Put $Z=(X-\mu)/\sigma$. For unequal deviations, the sharp Selberg bound~\cite{selberg1940} is
\begin{equation}\label{eq:Selberg}
	\Pp(Z\le-r\ \text{or}\ Z\ge s)\le
	\begin{cases}
		1,&rs\le1,\\
		\dfrac{(s-r)^2+4}{(s+r)^2},&rs\ge1,\quad r(s-r)\le2,\\[1mm]
		\dfrac1{1+r^2},&r(s-r)\ge2,
	\end{cases}
	\qquad 0<r\le s.
\end{equation}

Additional assumptions on the distribution of $X$, such as symmetry, unimodality or log-concavity, can substantially improve the bounds. 

\medskip\noindent{\bf Symmetry.}  Symmetry alone yields the sharp one-sided bound
\[
 \Pp(Z\ge a)=\Pp(Z\le-a)\le \frac12\min\left\{1,a^{-2}\right\}.
\]
Each tail has half the two-sided probability, while the sharp two-sided bound remains $\min\{1,a^{-2}\}$; see also~\cite[Section~3]{ion2023}.

\label{sec:unimodal-comparison}

\medskip\noindent{\bf Unimodality and the role of the center.} A probability distribution of an r.v. $X$ is \emph{unimodal with mode $m$} (to be referred to as unimodal $X$) if its cumulative distribution function (CDF) $F(x)$ is convex for $x\le m$ and concave for $x\ge m$ and may have an atom at $x=m$. For an absolutely continuous $X$, this means that the density $f(x)=F'(x)$ is nondecreasing for $x\le m$ and nonincreasing for $x\ge m$. 

For a unimodal r.v. $X$ with mode $m$ and $\tau^2=\E(X-m)^2>0$, Gauss's inequality \cite[\S\S9--10]{gauss1823} \cite[Theorem~4.2]{ion2023} states 
\[
\Pp(|X-m|\ge a\tau)\le G(a) =  \begin{cases}   1-a/\sqrt3,&0<a\le2/\sqrt3,\\   4/(9a^2),&a\ge2/\sqrt3.  \end{cases}
\]
It concerns deviations from the mode, which need not equal the mean. When $m=\mu$, it becomes a sharp bound in units of $\sigma$. For symmetric unimodal r.v.'s the sharp one-sided and two-sided bounds are, respectively, $G(a)/2$ and $G(a)$.

When the mean equals a mode, the sharp one-sided bound is also explicit \cite[Theorem~6.1]{ion2023}:
\[
 \Pp(Z\ge a)\le H(a)=1-\frac{3}{2x_a}{,}\qquad  x_a=\frac{w_a+1+w_a^{-1}}2,\qquad w_a=\left(\frac{\sqrt{3+a^2}+\sqrt3}{a}\right)^{2/3}{.}
\]
The identity $a^2x_a^2(2x_a-3)=3$ shows that this is the bound in the cited theorem.

For the unrestricted mode, Mercadier and Strobel~\cite{mercadier2021} derived the sharp one-sided inequality
\begin{equation}\label{eq:unimodal-one-comparison}
 \Pp(Z\ge a)\le U(a)=
 \begin{cases}
  \dfrac{3-a^2}{3(1+a^2)},&0<a\le\sqrt{5/3},\\[1mm]
  \dfrac4{9(1+a^2)},&a\ge\sqrt{5/3}{,}
 \end{cases}
\end{equation}
and reflection yields the same lower-tail bound; see also \cite[Theorem~5.2]{ion2023}, in particular, for the attaining r.v.'s. 
An earlier derivation for continuous unimodal distributions appears in Bottomley\textquotesingle s 2001--2002 note~\cite{bottomley2002}.

For arbitrary unimodal r.v.'s, the usual mean-centered Vysochanski\u\i--Petunin inequality \cite{vp1979,ion2023} yields 
\[
\Pp(|Z|\ge a)\le4/(9a^2){,}\qquad a\ge\sqrt{8/3}{,}
\] 
with a sufficient but not optimal threshold. The bound is sharp throughout this published range~\cite[Corollary~5.4]{ion2023}. The next theorem provides a sharp bound for all $a>0$, see Appendix~\ref{app:unimodal-proof} for the proof. Bottomley~\cite{bottomley2002} stated this result with an explicitly incomplete proof sketch; the later Stack Exchange answer~\cite{henry2011} restates it.

\begin{theorem}[Sharp two-sided unimodal inequality]\label{thm:unimodal-all}
Let $X$ be a unimodal r.v. with arbitrary mode, mean $\mu$, and variance $\sigma^2\in(0,\infty)$. Let $a_*$ be the largest positive root of $7a_*^6-14a_*^4-a_*^2+4=0$, i.e., $a_*=1.385391689\ldots$. Then, for $a>0$,
\[
 \Pp(|X-\mu|\ge a\sigma)\le U_2(a)=
 \begin{cases}
  1-\dfrac{16a^4}{9(1+a^2)^2},&0<a\le a_*,\\[2mm]
  \dfrac4{9a^2},&a\ge a_*.
 \end{cases}
\]
Both branches are sharp. For the first, a standardized attaining r.v. has mass
\[
 p_a=\frac{3-a^2}{3(1+a^2)}
\]
at $a$, with the remaining mass uniform on $[-(3+a^2)/(2a),a]$. For the second, an attaining r.v. has mass $1-4/(3a^2)$ at zero and the remaining mass uniform on $[-3a/2,3a/2]$. At $a=a_*$ both r.v.'s attain the bound.
\end{theorem}

For $0<a\le\sqrt{5/3}$, the first attaining distribution above is also the one-sided extremizer in Ion et al.~\cite[Theorem~5.2]{ion2023}.

\medskip\noindent{\bf Log-concavity.} The present work establishes the sharp two-sided Chebyshev inequality for distributions with log-concave densities. Examples include normal, uniform, exponential and Laplace distributions, gamma densities of shape at least one, and beta densities with both shape parameters at least one. Log-concavity is preserved by affine transformations and conditioning on intervals. For background, see~\cite{saumard2014,bagnoli2005}.

For log-concave densities, Grechuk et al.~\cite[Proposition~11 and Example~8]{gmz2010} reduced the sharp one-sided bound to one-variable optimization, and Pinelis~\cite[Theorem~2.5]{pinelis2026} gives an explicit parametrization. Related work by Pinelis~\cite{pinelis2026nearmean} bounds $\Pp(0<Z<\delta)$, an interval with one endpoint at the mean. Our Theorem~\ref{thm:main} determines the sharp two-sided deviation probability.

The symmetric two-sided problem is related to extremal slabs in convex bodies. Barthe and Koldobsky \cite[Lemmas~4--5 and Proposition~6]{barthe2003} reduced the minimization of the second moment of a symmetric log-concave distribution with prescribed probability on a central interval to distributions with densities proportional to $\exp(-p|x|)$ on a symmetric interval, allowing the untruncated limit, and proved that the uniform distribution is optimal when the prescribed probability does not exceed $3/4$. This symmetric problem is also treated by He, Tkocz, and Wyczesany~\cite[Section~3.1]{htw2025}. For general, not necessarily symmetric, log-concave densities, Fradelizi and Guédon~\cite{fg2004,fg2006} showed that optimizing the second moment for a given probability on an interval reduces to densities whose logarithms have at most two affine pieces; for the corresponding one-dimensional result, see \cite[Theorem~3.6]{mnr2026}.

Log-concave CDFs have also been studied in reliability and statistics. Sengupta and Nanda~\cite{sengupta1999} establish properties of this class and sharp reliability inequalities. Goroncy and Rychlik~\cite{goroncy2025} obtain sharp mean--variance bounds for expectations of order statistics from distributions in this class, including possible endpoint atoms. Chu, Ling, and Yuan~\cite{chu2026} develop estimation under CDF log-concavity for interval-censored data.

The density proof relies on Pinelis' global attainment and reduction theorem~\cite[Theorem~1.1]{pinelis2026}, which supplies an extremizer with at most two exponential pieces and initially allows infinite support endpoints. Conditioning excludes unbounded support; analytical estimates and an interval certificate exclude asymmetric candidates with larger tails than the one-sided or symmetric bounds. For log-concave CDFs, we recall the known lower-tail inequality~\cite{rychlik2003,fgn2017} and its distinct upper-tail counterpart, obtained from Rychlik's general convex-transform bound by a limiting argument. A polygonal comparison of logarithmic quantiles gives a two-parameter reduction for unequal deviations and an explicit formula in two probability parameters for equal deviations.

We apply the two-sided density inequality to minimum-cost blending with lower and upper quality limits. For recipes whose expected quality equals the target, a chance constraint required to hold under every jointly log-concave distribution with the specified mean and covariance has an exact second-order cone reformulation. A synthetic three-feedstock example compares its optimal cost with those obtained from ordinary Chebyshev's inequality and from two sharp one-sided inequalities.

Section~\ref{sec:statements} states and illustrates the sharp density inequalities, followed by the blending application in Section~\ref{sec:application}. Sections~\ref{sec:reduction} and~\ref{sec:exclusion} develop the proof, from the reduction to stationary densities through the exclusion of asymmetric candidates. Sections~\ref{sec:cdf} and~\ref{sec:cdf-two-sided} treat the one-sided and two-sided CDF inequalities, and Section~\ref{sec:evaluation} compares the bounds numerically. The appendices contain the unimodal proof (Appendix~\ref{app:unimodal-proof}), auxiliary analytical estimates (Appendix~\ref{app:analytic}), and the full interval verification and reproduction instructions (Appendix~\ref{app:interval}).

\section{Sharp Chebyshev inequalities for log-concave densities}\label{sec:statements}

The sharp two-sided inequality involves the tail probabilities of standardized truncated exponential distributions and symmetric truncated exponential distributions. We denote the corresponding bounds by $\phi$ and $\Psi$. We first define these functions and state the main result, then give examples and recall the known inequalities on which its proof relies.

A probability density $f:\R\to[0,\infty)$ is \emph{log-concave} if
\[
 f((1-\lambda)x+\lambda y)\ge  f(x)^{1-\lambda}f(y)^\lambda,  \qquad x,y\in\R,\quad 0<\lambda<1.
\]
Equivalently, its positive set is an interval and $\log f$ is concave there; one may write $f=e^{-V}$ with an extended-valued convex function $V$. We use the continuous version of $f$ on the interior of its support, which is the closure of $\{f>0\}$. Endpoint values of the density do not affect its probabilities. A density is \emph{log-affine} on an interval if its logarithm is affine there, i.e., $\log f(x)=\alpha+\beta x$. It is \emph{two-piece log-affine} if its logarithm is continuous and affine on each side of at most one point, called the \emph{kink}. Thus a two-piece log-affine density is the same as a two-piece exponential density in the terminology of~\cite{pinelis2026}.

In Sections~\ref{sec:statements}--\ref{sec:exclusion}, ``log-concave distribution'' means a distribution with a log-concave density. In particular it has no atoms. Unless a limiting or auxiliary r.v. is explicitly included, all r.v.'s under consideration have finite positive variance. We write $\Pp$ for probability and $\E$, $\Var$, and $\Cov$ for expectation, variance, and covariance, respectively, $\ind_D$ for the indicator of a set $D$, and $u_+=\max\{u,0\}$. Thus $\Cov(U,V)=\E[(U-\E U)(V-\E V)]$ and $\Var(U)=\Cov(U,U)$. Standardizing $X$ means replacing it by $(X-\E X)/\sqrt{\Var(X)}$. Let $\mathcal L$ be the class of standardized log-concave r.v.'s and $\mathcal L_{\rm sym}$ its subclass symmetric about zero. We also call r.v.'s from $\mathcal L$ \emph{isotropic}: they have mean zero and variance one. Let
\[
 M(a)=\sup_{X\in\mathcal L}\Pp(X\ge a),\qquad \Theta(a)=\sup_{X\in\mathcal L}\Pp(|X|\ge a),\qquad \Theta_{\rm sym}(a)=\sup_{X\in\mathcal L_{\rm sym}}\Pp(|X|\ge a).
\]
A bound is \emph{sharp} if it equals the corresponding supremum for every fixed $a$.

\subsection{The one-sided bound}

For $\theta\in\R$, let $Y_\theta$ have density
\begin{equation}\label{eq:truncated-exponential}
 h_\theta(y)=\frac{\theta e^{\theta y}}{e^\theta-1}\ind_{(0,1)}(y), \qquad h_0(y)=\ind_{(0,1)}(y){,}
\end{equation}
and let $Z_\theta=(Y_\theta-m_\theta)/s_\theta$ with
\begin{equation}\label{eq:one-moments}
 m_\theta=\frac{e^\theta}{e^\theta-1}-\frac1\theta,\qquad  s_\theta^2=\frac1{\theta^2}-\frac{e^\theta}{(e^\theta-1)^2},  \quad m_0=\frac12,\quad s_0^2=\frac1{12}.
\end{equation}
The values at zero are limits. The extended parameter interval $[-\infty,\infty]$ includes the limiting r.v.'s $Z_{-\infty}=E-1$ and $Z_{+\infty}=1-E$, with $E\sim\Exp(1)$, meaning that $E$ has density $e^{-x}\ind_{(0,\infty)}(x)$. For finite $\theta$ and $a\ge0$, set $z=m_\theta+a s_\theta>0$ and define
\begin{equation}\label{eq:one-tail}
 T(\theta,a)=
 \begin{cases}
 (e^\theta-e^{\theta z})/(e^\theta-1),&z<1,\ \theta\ne0,\\
 1-z,&z<1,\ \theta=0,\\
 0,&z\ge1.
 \end{cases}
\end{equation}
At the infinite parameters use
\[
 T(-\infty,a)=e^{-a-1},\qquad
 T(+\infty,a)=\bigl(1-e^{a-1}\bigr)_+.
\]
The first sharp bound is the explicit scalar maximum
\begin{equation}\label{eq:phi-def}
\displaystyle\phi(a)=\max_{\theta\in[-\infty,\infty]}T(\theta,a).
\end{equation}

\subsection{The symmetric bound}

For $q\in[0,\infty)$, let $V_q$ have the symmetric density
\begin{equation}\label{eq:symmetric-density}
 \ell_q(x)=\frac{q e^{-q|x|}}{2(1-e^{-q})}\ind_{(-1,1)}(x),  \qquad \ell_0(x)=\frac12\ind_{(-1,1)}(x).
\end{equation}
Its variance is
\[
 v(q)=\frac{2-e^{-q}(q^2+2q+2)}{q^2(1-e^{-q})},\qquad v(0)=\frac{1}{3}.
\]
The standardized tail is
\[
 S(q,a)=\left[\frac{e^{-qa\sqrt{v(q)}}-e^{-q}}{1-e^{-q}}\right]_+,  \quad q>0,
\]
with $S(0,a)=(1-a/\sqrt3)_+$ and $S(\infty,a)=e^{-\sqrt2a}$. The last value is the tail of the variance-one Laplace density $2^{-1/2}e^{-\sqrt2|x|}$. Let
\begin{equation}\label{eq:psi-def}
\Psi(a)=\max_{q\in[0,\infty]}S(q,a).
\end{equation}
The intervals with infinite endpoints in~\eqref{eq:phi-def} and \eqref{eq:psi-def} are compactified parameter intervals. The standardized laws vary weakly continuously on these intervals and are all atomless, so their tails are jointly continuous in the parameter and threshold. Both maxima therefore exist.

\subsection{The two-sided inequality}

The following theorem gives the sharp two-sided inequality for log-concave densities, together with the known one-sided inequality from Proposition~\ref{prop:one-sided}.

\begin{theorem}[Sharp Chebyshev inequalities]\label{thm:main}
Let $X$ have a log-concave density, mean $\mu$, and variance
$\sigma^2\in(0,\infty)$. For $a\ge0$,
\begin{equation}\label{eq:sharp-one}
\Pp(X-\mu\ge a\sigma)\le\phi(a),\qquad  \Pp(X-\mu\le-a\sigma)\le\phi(a),
\end{equation}
\begin{equation}\label{eq:sharp-two}
\Pp(|X-\mu|\ge a\sigma)\le\max\{\phi(a),\Psi(a)\}.
\end{equation}
All three inequalities are sharp for every $a$, with equality attained by an admissible r.v. in each case. More precisely,
\begin{equation}\label{eq:main-identity}
 M(a)=\phi(a),\qquad \Theta_{\rm sym}(a)=\Psi(a),\qquad
 \Theta(a)=\max\{\phi(a),\Psi(a)\}.
\end{equation}
\end{theorem}

Evaluating the right-hand side of~\eqref{eq:sharp-two} requires two one-parameter maximizations. For each fixed $a$, some distribution attains equality; the attaining distribution may depend on the threshold.

\subsection{Numerical illustration and equality cases}

The larger of the two component bounds determines an equality case. If $\Psi(a)\ge\phi(a)$, any standardized symmetric truncated exponential attaining $\Psi(a)$ attains the two-sided bound. If $\phi(a)\ge\Psi(a)$, take a standardized truncated exponential attaining the upper-tail bound $\phi(a)$. Its two-sided probability is also $\phi(a)$, by Theorem~\ref{thm:main}. In this case, the attaining $Z_\theta$ has zero opposite-tail probability.

Table~\ref{tab:values} evaluates the exact formulas~\eqref{eq:phi-def} and~\eqref{eq:psi-def} numerically and compares them with the classical moment bounds. These approximations illustrate the size of the improvement and are not used in the proof.
\begin{table}[ht]
\centering
\begin{tabular}{@{}rccccc@{}}
\toprule
$a$ & $\phi(a)$ & $\Psi(a)$ & $\Theta(a)$ & Cantelli & Chebyshev\\
\midrule
0.0 & 0.63212056 & 1.00000000 & 1.00000000 & 1.00000000 & 1.00000000 \\
0.5 & 0.40674178 & 0.71132487 & 0.71132487 & 0.80000000 & 1.00000000 \\
1.0 & 0.21132487 & 0.42264973 & 0.42264973 & 0.50000000 & 1.00000000 \\
1.5 & 0.10809973 & 0.16232771 & 0.16232771 & 0.30769231 & 0.44444444 \\
2.0 & 0.05794799 & 0.06574478 & 0.06574478 & 0.20000000 & 0.25000000 \\
3.0 & 0.01892013 & 0.01445548 & 0.01892013 & 0.10000000 & 0.11111111 \\
4.0 & 0.00676060 & 0.00349358 & 0.00676060 & 0.05882353 & 0.06250000 \\
6.0 & 0.00091188 & 0.00020649 & 0.00091188 & 0.02702703 & 0.02777778 \\
\bottomrule
\end{tabular}
\caption{Numerical evaluations of the sharp log-concave bounds and
the classical bounds. The columns $\phi$ and Cantelli concern one-sided tails; $\Psi$, $\Theta$, and Chebyshev concern two-sided tails. Entries are rounded to eight decimal places.}
\label{tab:values}
\end{table}

\FloatBarrier

For comparison, Lov\'asz and Vempala~\cite[Lemma~5.7]{lovasz2007} and Pinelis~\cite[Theorem~2.7]{pinelis2026} give the simpler exponential estimates
\[
 \Theta(a)\le\min\{1,e^{1-a}\},\qquad
 \Theta(a)\le2C_{\sup}e^{-a},\qquad a\ge0,
 \quad C_{\sup}=0.681100549\ldots.
\]
Here $C_{\sup}$ is Pinelis' optimal one-sided exponential constant; applying his one-sided estimate to $X$ and $-X$ and adding gives the second bound. The first estimate uses only the second moment and log-concavity; the second also uses centering. Theorem~\ref{thm:main} gives the pointwise sharp two-sided probability under the density and moment assumptions used here.

\subsection{The known one-sided and symmetric inequalities}

We recall the sharp one-sided and symmetric inequalities needed in the proof of Theorem~\ref{thm:main}.

\begin{proposition}[One-sided bound]\label{prop:one-sided}
 For every $a\ge0$, $M(a)=\phi(a)$, and the bound is attained. In particular, $M(0)=1-e^{-1}$.
\end{proposition}

\begin{proof}
For $a>0$, Grechuk et al.~\cite[Proposition~11 and Example~8]{gmz2010}
give the scalar reduction, and Pinelis~\cite[Theorem~2.5, (2.9)]{pinelis2026}
gives its explicit form. With his threshold $b=a$ and rate parameter
$r=-\theta$, his function is $p_{1,b}(r)=T(-r,b)$, including the limiting
laws, so the bound is~\eqref{eq:phi-def}.
At zero, Lov\'asz--Vempala~\cite[Lemma~5.4]{lovasz2007}, applied to $-X$,
gives $M(0)=1-e^{-1}$, attained by $1-E$.
\end{proof}

\begin{proposition}[Symmetric bound]\label{prop:symmetric}
 For all $a\ge0$, $\Theta_{\rm sym}(a)=\Psi(a)$, and the bound is attained.
 Moreover,
 \begin{equation}\label{eq:sym-uniform}
  \Psi(a)=1-\frac a{\sqrt3},\qquad 0\le a\le\frac{3\sqrt3}{4}.
 \end{equation}
 The sharp one-sided bound within the symmetric subclass is $\Psi(a)/2$.
\end{proposition}

\begin{proof}
Barthe and Koldobsky~\cite[Lemmas~4--5]{barthe2003} reduce the
fixed-central-mass second-moment problem to symmetric truncated
exponentials; see also~\cite[Section~3.1]{htw2025}.
For a symmetric variance-one $X$ and $a>0$ with positive tail,
their replacement $Y$ for $X/a$ has the same central mass on $[-1,1]$
and standard deviation $s\le1/a$. Thus
\[
 \Pp(|Y|/s\ge a)\ge\Pp(|Y|\ge1)=\Pp(|X|\ge a).
\]
Standardization gives~\eqref{eq:symmetric-density}, with $q$ equal
to the exponential rate times the support radius, including the
uniform and Laplace limits. Hence the sharp bound is $\Psi$,
with attainment as noted after~\eqref{eq:psi-def}.
Their Proposition~6 gives the uniform range~\eqref{eq:sym-uniform}
after rescaling. Symmetry gives the one-sided bound, and $a=0$ is immediate.
\end{proof}

\section{Minimum-cost blending with a two-sided quality requirement}\label{sec:application}

A blend can be rejected because an ingredient concentration is either too low or too high. For example, an alloy may require an alloying element to lie within a specified interval. This gives a natural two-sided chance constraint: choose the feedstock proportions at minimum cost while keeping the probability of an unacceptable composition below a prescribed level.

Chance-constrained blending is studied by Yang~\cite{yang2023};
two-sided ore-quality constraints under Gaussian uncertainty appear
in~\cite{pathiranage2026}. Related conic formulations are developed
in~\cite{calafiore2006,xie2018,vanparys2016,lubin2016}.
Our contribution is the sharp safety coefficient and exact reformulation
for the joint log-concave moment class, allowing asymmetry and dependence.

\subsection{An exact reformulation for a centered quality interval}

Let $\xi\in\R^n$ be the vector of uncertain feedstock concentrations, with known mean $\mu\in\R^n$ and positive-definite covariance matrix $\Sigma$. Denote by $\mathfrak P(\mu,\Sigma)$ the class of all distributions on $\R^n$ with these moments and a jointly log-concave density. A recipe $x\ge0$, $\mathbf1^\top x=1$, has quality
\[
 Q(x,\xi)=x^\top\xi,\qquad
 \E Q(x,\xi)=\mu^\top x,\qquad
 s(x)=\sqrt{x^\top\Sigma x}=\|\Sigma^{1/2}x\|_2.
\]
Linear projections preserve log-concavity~\cite{prekopa1973,saumard2014}, so Theorem~\ref{thm:main} applies to this quality variable.

Suppose the acceptable quality interval is $[q_0-d,q_0+d]$, where $d>0$. We first require the recipe to meet the target in expectation, $\mu^\top x=q_0$. This is a design requirement. For feedstock costs $c\in\R^n$ and an allowed rejection probability $\epsilon\in(0,1)$, the distributionally robust blending problem is
\begin{equation}\label{eq:blend-robust}
 \begin{aligned}
 \min_x\quad &c^\top x\\
 \text{subject to}\quad
 &x\ge0,\qquad \mathbf1^\top x=1,\qquad \mu^\top x=q_0,\\
 &\inf_{P\in\mathfrak P(\mu,\Sigma)}
   P\bigl(|x^\top\xi-q_0|\le d\bigr)\ge1-\epsilon.
 \end{aligned}
\end{equation}
The infimum requires the quality guarantee to hold for every distribution in the specified class.

The sharp two-sided bound determines a single safety coefficient,
\begin{equation}\label{eq:blend-coefficient}
 \kappa_\epsilon=\inf\{a>0:\Theta(a)\le\epsilon\},
 \qquad \Theta(a)=\max\{\phi(a),\Psi(a)\}.
\end{equation}

\begin{proposition}[Centered two-sided chance constraint]\label{prop:blend-reformulation}
For every recipe with $\mu^\top x=q_0$, the chance constraint in~\eqref{eq:blend-robust} is equivalent to
\begin{equation}\label{eq:blend-cone}
 \kappa_\epsilon\|\Sigma^{1/2}x\|_2\le d.
\end{equation}
Consequently, replacing that chance constraint by~\eqref{eq:blend-cone} gives a second-order cone program with the same feasible recipes and optimal value.
\end{proposition}
\begin{proof}
For a fixed recipe, put $s=s(x)>0$ and $a=d/s$. The standardized projection $Z=(x^\top\xi-q_0)/s$ has a log-concave density. Theorem~\ref{thm:main} therefore gives a rejection probability at most $\Theta(a)$. The distinction between strict and non-strict tail events is immaterial because the projection has a density.

We also need to show that allowing a vector of feedstock qualities does not reduce the worst-case probability. Let $Z$ be an attaining standardized scalar random variable from Theorem~\ref{thm:main}. Set $u=\Sigma^{1/2}x/s$ and choose an orthogonal matrix $O$ whose first column is $u$. For $n>1$, take an independent standard Gaussian vector $G\in\R^{n-1}$ and define
\[
 \xi=\mu+\Sigma^{1/2}O(Z,G)^\top.
\]
Its density is jointly log-concave: the density of $(Z,G)$ is a product of log-concave densities, and the affine map is invertible. Its mean is $\mu$, its covariance is $\Sigma$, and $(x^\top\xi-q_0)/s=Z$. For $n=1$ the same construction uses $Z$ alone. Thus the worst-case rejection probability is exactly $\Theta(d/s)$.

By Section~\ref{sec:statements}, $\Theta$ is continuous and nonincreasing, with $\Theta(0)=1$ and $\Theta(a)\to0$. Hence $\Theta(a)\le\epsilon$ exactly when $a\ge\kappa_\epsilon$, which is equivalent to~\eqref{eq:blend-cone}. The remaining constraints are linear.
\end{proof}

The class $\mathfrak P(\mu,\Sigma)$ uses only the specified moments and joint log-concavity. If additional information restricts the class, for example known support bounds or independence, condition~\eqref{eq:blend-cone} remains sufficient, but the preceding exactness assertion need not hold for that smaller class.

If the mean is not fixed at $q_0$, the same theorem gives the sufficient convex condition
\begin{equation}\label{eq:blend-offcenter}
 |\mu^\top x-q_0|+\kappa_\epsilon\|\Sigma^{1/2}x\|_2\le d.
\end{equation}
Indeed, the central interval of radius $\kappa_\epsilon s(x)$ about $\mu^\top x$ then lies inside the quality interval. Condition~\eqref{eq:blend-offcenter} is a safe approximation; the exact equivalence above concerns the centered case. An off-center interval gives unequal deviations from the mean, whose sharp density bound is not determined here.

\subsection{A three-feedstock example}

The following synthetic data, in normalized units, illustrate the effect on the optimal recipe:
\begin{gather*}
 \mu=(0.2,0.5,0.8)^\top,\qquad c=(1,1.5,1.1)^\top,\\
 \Sigma=\operatorname{diag}(0.06^2,0.008^2,0.06^2),\qquad
 q_0=0.5,\quad d=0.04,\quad \epsilon=0.05.
\end{gather*}
These values are an illustration, rather than an industrial calibration. The middle feedstock is more expensive and has much smaller variance. The diagonal covariance specifies zero correlations; independence is not imposed.

The mass and mean constraints give $x=(t,1-2t,t)$, with $0\le t\le1/2$. Its cost and variance are
\begin{equation}\label{eq:blend-scalar}
 c^\top x=1.5-0.9t,\qquad
 s(x)^2=0.0072t^2+0.000064(1-2t)^2.
\end{equation}
The cost decreases with $t$, so the optimum is the largest feasible value of $t$. For any safety coefficient $\kappa$ in the comparison below, this value is the larger root of $s(x)^2=(d/\kappa)^2$.

We compare four ways to enforce the same two-sided quality requirement. Ordinary Chebyshev's inequality gives $\kappa=\epsilon^{-1/2}$. A log-concave density is unimodal, so Theorem~\ref{thm:unimodal-all} also applies; at $\epsilon=0.05$, its safety coefficient is $2/(3\sqrt\epsilon)$. Applying the sharp log-concave one-sided inequality to each tail and using Boole's inequality gives
\[
 \Pp(|Q-q_0|>d)\le2\phi(d/s(x)),\qquad
 \kappa_{\rm one}=\inf\{a>0:2\phi(a)\le\epsilon\}.
\]
In this centered problem both one-sided bounds are the same, so allocating $\epsilon/2$ to each tail imposes no additional loss within this separate-tail approach. The new two-sided inequality instead uses $\kappa_\epsilon$ from~\eqref{eq:blend-coefficient}. Both log-concave comparisons use exactly the same uncertainty class and moments.

\begin{table}[htbp]

\centering
\begin{tabular}{@{}lrrr@{}}
\toprule
Inequality used & Safety coefficient $\kappa$ & Optimal $t$ & Minimum cost\\
\midrule
Ordinary Chebyshev & 4.47214 & 0.06657 & 1.44009\\
Sharp unimodal inequality & 2.98142 & 0.14307 & 1.37123\\
Two sharp one-sided inequalities & 2.74003 & 0.15962 & 1.35634\\
Sharp two-sided log-concave inequality & 2.16907 & 0.21036 & 1.31068\\
\bottomrule
\end{tabular}
\caption{Numerical approximations for the synthetic blending example at rejection probability $0.05$. Values are rounded to five decimal places; the constraints are defined by the exact coefficients, not by the rounded entries.}\label{tab:blend}
\end{table}

The approximate optimal recipes for the sharp two-sided bound and
the two separate one-sided bounds are, respectively,
\begin{align*}
 x_{\rm two}&=(0.21036,0.57929,0.21036),\\
 x_{\rm one}&=(0.15962,0.68075,0.15962).
\end{align*} The two-sided bound permits less of the expensive low-variance feedstock while retaining the same distributionally robust quality requirement. The minimum cost is approximately $3.37\%$ lower than for the separate one-sided inequalities and $8.99\%$ lower than for ordinary Chebyshev's inequality. At this rejection probability the symmetric component $\Psi$ determines $\kappa_\epsilon$; symmetry of the uncertain qualities is not assumed.

The source package includes \texttt{blending-example.py} and its numerical output. As with Table~\ref{tab:values}, the displayed scalar maxima are illustrative numerical approximations. The exact robust reformulation follows from the proved inequality and the sharpness construction above.
\FloatBarrier

\section{Reduction to stationary densities}\label{sec:reduction}

The known one-sided and symmetric extremizers already give $\Theta(a)\ge\max\{\phi(a),\Psi(a)\}$. To prove Theorem~\ref{thm:main}, we must show that no other log-concave density has a larger two-sided tail. Pinelis' reduction theorem first supplies an extremizer with at most two exponential pieces. The cases below organize the rest of the proof; their justifications are developed in this section and Section~\ref{sec:exclusion}.

\begin{center}
\begin{tabular}{@{}p{0.31\linewidth}p{0.64\linewidth}@{}}
\toprule
Candidate & Result that settles the case\\
\midrule
One inactive tail & Proposition~\ref{prop:one-sided}: the probability is at most $\phi(a)$.\\[1mm]
Unbounded support & Proposition~\ref{prop:bounded-support}: excluded by conditioning.\\[1mm]
One exponential piece & Proposition~\ref{prop:affine-face}: comparison with $\phi(a)$ and $\Psi(a)$.\\[1mm]
Symmetric density & Proposition~\ref{prop:symmetric}: the probability is at most $\Psi(a)$.\\[1mm]
Asymmetric, short piece $p\le1/4$ & Proposition~\ref{prop:short-piece}: excluded analytically.\\[1mm]
Asymmetric, right slope $q\ge60$ & Theorem~\ref{thm:steep}: excluded analytically.\\[1mm]
Remaining asymmetric candidates & Proposition~\ref{prop:certificate}: a direct comparison certificate completes the exclusion.\\
\bottomrule
\end{tabular}
\end{center}

\subsection{Attainment and bounded support}

\begin{proposition}[Attainment and two-piece reduction]\label{prop:localization}
For $a,b>0$, the supremum
\[
 \sup_{X\in\mathcal L}\Pp(X\le-a\ \text{or}\ X\ge b)
\]
is attained by an r.v. with a two-piece log-affine density
\begin{equation}\label{eq:FG-density}
 f(x)=e^{-\max\{\ell_1(x),\ell_2(x)\}}\ind_{(A,B)}(x),  \qquad -\infty\le A<B\le\infty,
\end{equation}
where $\ell_1$ and $\ell_2$ are affine functions, possibly equal.
\end{proposition}
\begin{proof}
Apply Pinelis' theorem~\cite[Theorem~1.1]{pinelis2026} to $H=\ind_{(-a,b)}$, which is bounded, locally integrable, and lower semicontinuous. In particular, $|H|\le1$ satisfies the growth condition (1.7) in that theorem. The minimum of $\E H(X)$ over $\mathcal L$ is therefore attained in the two-piece subclass. Taking complements gives the required maximizer.
\end{proof}

The reduction permits infinite endpoints. For equal deviations,
Proposition~\ref{prop:bounded-support} rules them out. The sharp density
bound for unequal deviations is not determined here.

For a law $\rho$ with mean $m_\rho$ and standard deviation
$s_\rho>0$, write
\[
 \mathcal C_a(\rho)=\Pp_\rho(m_\rho-a s_\rho<X<m_\rho+a s_\rho).
\]
We say that a density has \emph{active} upper tail with cutoff $a>0$ if the r.v. exceeds $a$ with positive probability. Similarly, it has \emph{active} lower tail if r.v. is less than $-a$ with positive probability. If either tail is inactive, the two-sided tail is at most $\phi(a)$ by Proposition \ref{prop:one-sided}. 

\begin{proposition}[Bounded support of extremizers]\label{prop:bounded-support}
For $a>0$, every global maximizer of the standardized two-sided tail over log-concave r.v.'s has bounded support.
\end{proposition}
\begin{proof}
	Suppose a standardized maximizer $X$, with density $f$, has
	unbounded right support. For $R>a$, define
	\[
	p_R=\Pp(X>R),\qquad
	b_R=\E[X\ind_{\{X>R\}}],\qquad
	d_R=\E[X^2\ind_{\{X>R\}}].
	\]
	These are the mass and the first two unnormalized moments of
	the portion of the law removed by truncation. Since $\E X^2=1$,
	we have $d_R>0$, $d_R\to0$, and
	\[
	0\le p_R\le\frac{d_R}{R^2},\qquad
	0\le b_R\le\frac{d_R}{R}.
	\]
	
	Let $Y_R$ have the conditional law of $X$ given $X\le R$, with density
	\[
	f_R(x)=\frac{f(x)\ind_{(-\infty,R]}(x)}{1-p_R}.
	\]
	Write $m_R=\E Y_R$ and $s_R^2=\Var(Y_R)$. The conditional law
	has finite positive variance for every $R>a$. Define the
	standardized competitor $Z_R=(Y_R-m_R)/s_R$.
	Conditioning on a half-line and positive affine transformations
	preserve log-concavity, so ${Z_R \in\mathcal L}$ for all $R>a$.
	
	Using $\E X=0$ and $\E X^2=1$, we obtain
	\[
	m_R=-\frac{b_R}{1-p_R}=o(d_R),\qquad
	s_R^2=\frac{1-d_R}{1-p_R}-m_R^2
	=1-d_R+o(d_R).
	\]
	Consequently, $|Z_R|<a$ is equivalent to $L_R<Y_R<U_R$, where
	\[
		L_R=m_R-as_R=-a+\frac a2d_R+o(d_R),\qquad
		U_R=m_R+as_R=a-\frac a2d_R+o(d_R).
	\]
	Thus $-a<L_R<U_R<a<R$ for sufficiently large $R$.
	
	Put $C=\Pp(|X|<a)$. The support of $f$ is an interval containing
	points below zero and extending arbitrarily far to the right.
	Hence $a$ is an interior point, where $f$ is continuous and
	$f(a)>0$. It follows that
	\[
	\int_{U_R}^{a}f(x)\,dx
	=\frac a2f(a)d_R+o(d_R).
	\]
	Since $(L_R,U_R)\subset(-a,a)$ and $p_R=o(d_R)$,
	\[
	\Pp(|Z_R|<a)
	=\frac{\int_{L_R}^{U_R}f(x)\,dx}{1-p_R}
	\le C-\frac a2f(a)d_R+o(d_R)
	<C
	\]
	for sufficiently large $R$. Thus $Z_R$ has strictly larger
	two-sided tail probability than $X$, contradicting maximality.
	Applying the same argument to $-X$ excludes unbounded left support.
\end{proof}

\subsection{The one-piece family and two explicit competitors}

The uniform r.v. and the centered exponential will be used repeatedly:
\begin{equation}\label{eq:competitors}
 B_{\rm U}(a)=(1-a/\sqrt3)_+\le\Psi(a),\qquad  B_{\rm E}(a)=e^{-a-1}\le\phi(a),\quad a\ge0.
\end{equation}
Here $B_{\rm U}$ is the two-sided tail probability of the mean-zero, variance-one uniform distribution, while $B_{\rm E}$ is the upper-tail probability of $E-1$, with $E\sim\Exp(1)$. Both quantities can therefore be used to rule out a candidate maximizer with a smaller two-sided tail.

\begin{proposition}[The one-piece family]\label{prop:affine-face}
For the standardized truncated exponentials $Z_\theta$ defined in~\eqref{eq:truncated-exponential}--\eqref{eq:one-moments}, including their exponential limits, one has, for every $a\ge0$,
\[
 \sup_{\theta\in[-\infty,\infty]}\Pp(|Z_\theta|\ge a)  =\max\left\{\left(1-\frac a{\sqrt3}\right)_+,\phi(a)\right\}.
\]
In particular, if $X$ is isotropic and has a log-affine density, then
$\Pp(|X|\ge a)$ is at most the right-hand side of~\eqref{eq:sharp-two}.
\end{proposition}

\begin{proof}
Let $g_\theta$ be the density of the standardized r.v. $Z_\theta$.
Fradelizi's inequality~\cite[Theorem~8, (6)]{fradelizi1999},
applied to the even convex function $x^2$, gives
$g_\theta(0)\ge1/(2\sqrt3)$.
If both cutoffs are interior to the support, the exponential
density is convex on $[-a,a]$, so Jensen's inequality gives
\[
 \Pp(|Z_\theta|<a)\ge2a\,g_\theta(0)\ge a/\sqrt3.
\]
The tail is therefore at most $(1-a/\sqrt3)_+$.
With an inactive tail, Proposition~\ref{prop:one-sided} and
reflection give the upper bound $\phi(a)$.
This argument includes the atomless exponential limits, and
$a=0$ is immediate. The uniform member attains the first term;
taking suprema in $\Pp(|Z_\theta|\ge a)\ge\Pp(Z_\theta\ge a)$
gives the matching lower bound $\phi(a)$.
\end{proof}

\subsection{First-order conditions}\label{sec:stationary}

We can now restrict attention to asymmetric densities with two distinct exponential pieces and two active tails: the one-piece case is settled in Proposition \ref{prop:affine-face}, while Proposition~\ref{prop:symmetric} covers the symmetric case. We obtain the necessary conditions by varying the support endpoints, the two slopes, and the kink.

Fix $a>0$. Let $X$ have mean zero and variance one, and suppose
its density is a genuine two-piece log-affine density with bounded
support. Write this density as
\begin{equation}\label{eq:physical-family}
 f(x)=h_*\begin{cases}e^{u(x-c)},&A<x\le c,\\  e^{v(x-c)},&c<x<B,\end{cases}  \qquad A<c<B,\quad u>v,
\end{equation}
where $h_*>0$ normalizes the density and $A<-a<a<B$. By ``genuine'' we mean that both pieces have positive length and the slope drop is strict; this imposes no further regularity on a maximizer. After each variation we normalize and standardize the density, then evaluate its central probability. Minimizing that probability is equivalent to maximizing the standardized tail. A point is stationary if the first derivatives with respect to the endpoints, slopes, and kink all vanish.

\begin{theorem}[First-order characterization]\label{thm:stationarity}
At a stationary point of standardized central probability in family~\eqref{eq:physical-family}, put
\[
 C=\mathbb P(|X|<a),\quad \alpha=f(a)-f(-a),\quad \lambda=\tfrac a2\{f(-a)+f(a)\}>0.
\]
Then
\begin{equation}\label{eq:endpoints}
 \alpha=-\lambda(A+B),\qquad C=-\lambda(1+AB).
\end{equation}
With
\begin{equation}\label{eq:H}
 W(x)=\ind_{(-a,a)}(x)+\lambda(x-A)(x-B),
\end{equation}
the four identities
\begin{equation}\label{eq:orthogonality}
	\int_A^c W(x)f(x)\,dx
	=\int_A^c xW(x)f(x)\,dx
	=\int_c^B W(x)f(x)\,dx
	=\int_c^B xW(x)f(x)\,dx
	=0
\end{equation}
hold. Moreover $-a<c<a$ and $W(c)<0$.
Conversely, if there exists $\beta>0$ for which~\eqref{eq:orthogonality}
holds with $\ind_{(-a,a)}(x)+\beta(x-A)(x-B)$ in place of $W(x)$,
then $f$ is stationary.
\end{theorem}
\begin{proof}
Let $A,B,c,u,v,h_*$ be the parameters in~\eqref{eq:physical-family}.
Fix arbitrary real constants
$d_A,d_B,h_1,k_1,h_2,k_2$. For a real parameter $\varepsilon$
in a sufficiently small open interval containing zero, set
\[
A_\varepsilon=A+\varepsilon d_A,\qquad
B_\varepsilon=B+\varepsilon d_B,
\]
and define the affine functions
\[
\begin{aligned}
	\ell_{1,\varepsilon}(x)
	&=\log h_*+u(x-c)+\varepsilon(h_1+k_1x),\\
	\ell_{2,\varepsilon}(x)
	&=\log h_*+v(x-c)+\varepsilon(h_2+k_2x).
\end{aligned}
\]
Thus $d_A,d_B$ specify the endpoint changes, while $h_i,k_i$
specify the changes in the intercept and slope of branch $i$.
Because $u>v$ and $A<c<B$, for sufficiently small
$|\varepsilon|$ the first slope remains larger than the second,
and the two affine functions intersect inside
$(A_\varepsilon,B_\varepsilon)$. Hence
\[
g_\varepsilon(x)=
\exp\!\left(\min\{\ell_{1,\varepsilon}(x),
\ell_{2,\varepsilon}(x)\}\right)
\ind_{(A_\varepsilon,B_\varepsilon)}(x)
\]
is log-concave and $g_0=f$.

The function $g_\varepsilon$ need not integrate to one. Define
its mass and unnormalized moments by
\[
M_j(\varepsilon)=\int_{\R}x^jg_\varepsilon(x)\,dx,
\qquad j=0,1,2,
\]
and put
\[
f_\varepsilon(x)=\frac{g_\varepsilon(x)}{M_0(\varepsilon)},
\qquad
m_\varepsilon=\frac{M_1(\varepsilon)}{M_0(\varepsilon)},
\qquad
s_\varepsilon^2=
\frac{M_2(\varepsilon)}{M_0(\varepsilon)}-m_\varepsilon^2.
\]
These are the normalized density, its mean, and its variance.
Its standardized central probability is
\[
C_\varepsilon:=\mathcal C_a(f_\varepsilon)
=\frac{1}{M_0(\varepsilon)}
\int_{m_\varepsilon-as_\varepsilon}^{m_\varepsilon+as_\varepsilon}
g_\varepsilon(x)\,dx.
\]
Also define the unnormalized integral over the fixed interval
$(-a,a)$ by
\[
J(\varepsilon)=\int_{-a}^{a}g_\varepsilon(x)\,dx.
\]

A dot denotes differentiation with respect to $\varepsilon$ at
zero. Since $f$ has mass one, mean zero, and variance one,
\[
M_0(0)=1,\qquad M_1(0)=0,\qquad M_2(0)=1,
\]
and therefore
\[
\dot m=\dot M_1,\qquad
\dot s=\frac{\dot M_2-\dot M_0}{2}.
\]
Differentiating $C_\varepsilon$ gives the fixed-interval term
$\dot J$, the normalization term $-C\dot M_0$, and the
moving-boundary terms
\[
f(a)(\dot m+a\dot s)-f(-a)(\dot m-a\dot s)
=\alpha\dot m+2\lambda\dot s.
\]
Consequently,
\begin{equation}\label{eq:local-first-variation}
 \begin{aligned}
 \dot{\mathcal C}_a
 &=\dot J-C\dot M_0+\alpha\dot M_1
   +\lambda(\dot M_2-\dot M_0)\\
 &=\left.\frac{d}{d\varepsilon}\right|_0
   \int_{\R}\{\ind_{(-a,a)}(x)+P_2(x)\}
       g_\varepsilon(x)\,dx,
 \end{aligned}
\end{equation}
where $\dot{\mathcal C}_a=C_\varepsilon'|_{\varepsilon=0}$ and
\[
 P_2(x)=\lambda(x^2-1)+\alpha x-C.
\]
The coefficients $C,\alpha,\lambda$, and hence $P_2$, are held
fixed at their values for the original density $f$.
The Leibniz rule applies after splitting the integrals at the
intersection of the two affine branches. The boundary terms
there cancel because the two exponential pieces agree at their
intersection, including when it coincides with a cutoff.

\emph{Endpoint variations.}
After normalization and standardization, the perturbations just
defined remain in family~\eqref{eq:physical-family} for sufficiently
small $|\varepsilon|$. At a stationary density, their first
derivatives of $\mathcal C_a$ therefore vanish.

First vary $A$ while keeping $B$ and both affine functions fixed.
Since $A<-a$, the Leibniz rule in~\eqref{eq:local-first-variation}
gives
\[
\partial_A\mathcal C_a=-f(A+)P_2(A).
\]
Here $\partial_A$ denotes differentiation with respect to the left
support endpoint, followed by normalization and standardization.
Similarly, varying only the right endpoint gives
\[
\partial_B\mathcal C_a=f(B-)P_2(B).
\]
Both endpoints can move in either direction, and their one-sided
density values $f(A+),f(B-)$ are positive. Stationarity therefore
implies
\[
P_2(A)=P_2(B)=0.
\]
Since $P_2$ is a quadratic with leading coefficient $\lambda>0$,
\[
P_2(x)=\lambda(x-A)(x-B).
\]
Comparing its linear and constant coefficients with the definition
of $P_2$ proves~\eqref{eq:endpoints}. The fixed integrand
$\ind_{(-a,a)}+P_2$ in~\eqref{eq:local-first-variation} is therefore
exactly $W$ from~\eqref{eq:H}.

\emph{Variations of the affine branches.}
Now keep the support endpoints fixed and vary the intercepts and
slopes through $h_1,k_1,h_2,k_2$. For almost every $x\in(A,B)$,
\[
\left.\frac{d}{d\varepsilon}\right|_0 g_\varepsilon(x)
=
\begin{cases}
	(h_1+k_1x)f(x),&A<x<c,\\
	(h_2+k_2x)f(x),&c<x<B.
\end{cases}
\]
The moving intersection contributes no additional boundary term,
because the two pieces agree there. Hence
\eqref{eq:local-first-variation} gives
\[
\begin{aligned}
	0=\dot{\mathcal C}_a
	={}&h_1\int_A^c W(x)f(x)\,dx
	+k_1\int_A^c xW(x)f(x)\,dx\\
	&+h_2\int_c^B W(x)f(x)\,dx
	+k_2\int_c^B xW(x)f(x)\,dx.
\end{aligned}
\]
The four coefficients are arbitrary and can be varied separately,
so all four integrals vanish. This proves~\eqref{eq:orthogonality}.

\emph{The converse.}
Suppose that the four identities in~\eqref{eq:orthogonality} hold
with
\[
W_\beta(x)=\ind_{(-a,a)}(x)+\beta(x-A)(x-B)
\]
in place of $W$, for some $\beta>0$. Keep this function fixed
during the following variations; in particular, $A,B$ in
$W_\beta$ remain the original support endpoints.

The endpoint contributions to the derivative of
$\int_{\R}W_\beta g_\varepsilon$ vanish because
$W_\beta(A)=W_\beta(B)=0$. The intercept and slope contributions
vanish by the four assumed integral identities. Thus
\[
\left.\frac{d}{d\varepsilon}\right|_0
\int_{\R}W_\beta(x)g_\varepsilon(x)\,dx=0
\]
for every choice of the six perturbation coefficients.
The same conclusion holds along any differentiable curve in the
two-piece family: its endpoint derivatives and the derivatives
of its affine coefficients give precisely these first-order
variations.

In particular, normalize and standardize the perturbed functions
by setting
\[
\widehat f_\varepsilon(x)
=s_\varepsilon f_\varepsilon(m_\varepsilon+s_\varepsilon x).
\]
This is a differentiable curve in the same family, with
$\widehat f_0=f$, and each $\widehat f_\varepsilon$ has mass one,
mean zero, and variance one. Consequently,
\[
\begin{aligned}
	\int_{\R}W_\beta(x)\widehat f_\varepsilon(x)\,dx
	&=
	\int_{-a}^a\widehat f_\varepsilon(x)\,dx
	+\beta\int_{\R}
	\{x^2-(A+B)x+AB\}\widehat f_\varepsilon(x)\,dx\\
	&=C_\varepsilon+\beta(1+AB).
\end{aligned}
\]
The derivative of the left-hand side is zero, while the quadratic
term on the right is constant. Therefore
$\dot{\mathcal C}_a=0$. Since the initial perturbation direction
was arbitrary, $f$ is stationary.

\emph{The position of the kink.}
Return to $W$ in~\eqref{eq:H}. On the portions of the support
outside $(-a,a)$,
\[
W(x)=\lambda(x-A)(x-B)<0.
\]
If $c\le-a$, this makes
$\int_A^c W(x)f(x)\,dx<0$, contradicting
\eqref{eq:orthogonality}. Similarly, $c\ge a$ would make
$\int_c^B W(x)f(x)\,dx<0$. Hence $-a<c<a$.

On either interval $I=(A,c)$ or $I=(c,B)$, the two zero integrals
in~\eqref{eq:orthogonality} force at least two sign changes of $W$.
Indeed, with no sign change, the integral of $Wf$ would be nonzero.
With exactly one sign change at $d\in I$, the function
$(x-d)W(x)f(x)$ would have a fixed sign and a nonzero integral,
whereas
\[
\int_I(x-d)W(x)f(x)\,dx
=
\int_I xW(x)f(x)\,dx
-d\int_I W(x)f(x)\,dx
=0.
\]
This is again a contradiction.

Each interval $I$ contains only one cutoff, so at least one of
its sign changes must occur at a zero of the central quadratic
\[
Q(x)=1+\lambda(x-A)(x-B),\qquad -a<x<a.
\]
Thus $Q$ has a root in $(-a,c)$ and another in $(c,a)$.
These are its only two roots, and its leading coefficient is
positive, so it is strictly negative between them.
In particular, $W(c)=Q(c)<0$, as required.
\end{proof}

\subsection{Reduction to two parameters}

The moment identities have the same form on both sides of the kink, so we solve them for one side first. Once its length and the common parameter are fixed, the next theorem determines the slope and cutoff uniquely. This will leave only two parameters for the full density.

For $0<p<1$, $b\in\R$, $t\ge0$, and integers $j\ge0$, define
\[
 E_j(b,t)=\int_0^t z^je^{-bz}\,dz,\qquad w_p(z)=(p-z)(1-p+z),
\]
\[
 B_j(p,b)=\int_0^p z^jw_p(z)e^{-bz}\,dz,\qquad \nu(p,b)=\frac{B_1(p,b)}{B_0(p,b)}.
\]

\begin{theorem}[Unique rate and cutoff for one support piece]\label{thm:side-inverse}
For every $p\in(0,1)$ and $\kappa>1/\{p(1-p)\}$, there is
exactly one pair $(b,t)\in\R\times(0,p)$ satisfying
\begin{equation}\label{eq:side-two}
 E_j(b,t)=\kappa B_j(p,b),\qquad j=0,1.
\end{equation}
Write this pair as $b=b(p,\kappa)$, $t=t(p,\kappa)$.
These functions are smooth. Let $\Delta$ be the variance of
the density proportional to $w_p(z)e^{-bz}$ on $(0,p)$ minus
the variance of the density proportional to $e^{-bz}$ on $(0,t)$,
and put
\begin{equation}\label{eq:side-auxiliary-quantities}
 \begin{aligned}
 S&=\kappa B_2(p,b)-E_2(b,t)=\kappa B_0(p,b)\Delta,\\
 \eta&=e^{-bt},\qquad \omega=\kappa p(1-p)-1.
 \end{aligned}
\end{equation}
Then $\Delta>0$, and all four partial derivatives are
\begin{equation}\label{eq:side-derivatives}
 \begin{aligned}
 \frac{\partial t}{\partial p}
 &=1+\frac\omega\eta>1,
 &\frac{\partial t}{\partial\kappa}
 &=\frac{B_0(p,b)}\eta>0,\\
 \frac{\partial b}{\partial p}
 &=-\frac{\omega t}{S}<0,
 &\frac{\partial b}{\partial\kappa}
 &=-\frac{B_0(p,b)(t-\nu(p,b))}{S}<0.
 \end{aligned}
\end{equation}
Each derivative holds the other member of the parameter pair $(p,\kappa)$ fixed.
Thus increasing either the length or $\kappa$ decreases the
rate and increases the cutoff.
\end{theorem}
The proof in Appendix~\ref{app:side-inverse} characterizes the
solution as the unique minimum of a mass-matching cutoff and
derives~\eqref{eq:side-derivatives} from this.

\begin{theorem}[Two scalar stationary equations]\label{thm:two-equations}
	Fix $a>0$. Choose $p\in(0,1)$, put $r=1-p$, and take
	$\kappa>1/(pr)$. Using Theorem~\ref{thm:side-inverse}, define
	\[
	b=b(p,\kappa),\quad q=b(r,\kappa),\quad
	t_L=t(p,\kappa),\quad t_R=t(r,\kappa).
	\]
	For a pair $(p,\kappa)$ satisfying $b+q>0$, let $Y$ have density
	\[
	f_Y(y)=\frac{1}{E_0(b,p)+E_0(q,r)}
	\begin{cases}
		e^{by},&-p<y\le0,\\
		e^{-qy},&0<y<r,\\
		0,&\text{otherwise}.
	\end{cases}
	\]
	This construction places the kink at zero and fixes the support
	length at $p+r=1$. Now set
	\[
	m=\E Y,\qquad s=\sqrt{\Var(Y)},\qquad X=\frac{Y-m}{s}.
	\]
	The standardized r.v. $X$ is stationary for $\mathcal C_a$ within
	the bounded family~\eqref{eq:physical-family}, with both tails active, if and only if
	\begin{equation}\label{eq:two-scalar}
		\mathcal F(p,\kappa):=m-\frac{t_R-t_L}{2}=0,\qquad
		\mathcal A(p,\kappa):=\frac{t_L+t_R}{2s}=a.
	\end{equation}
	Equivalently, these equations require
	$m-as=-t_L$ and $m+as=t_R$, so the cutoffs $-t_L,t_R$ coincide
	with the deviation thresholds for $Y$.

	Every isotropic stationary r.v. in the bounded genuine two-piece
	family~\eqref{eq:physical-family}, with both tails active, arises
	from this construction. Reflection exchanges the
	two sides and replaces $p$ by $1-p$. In particular, $p=1/2$ gives
	$b=q$ and $t_L=t_R$, yielding the symmetric stationary branch.
\end{theorem}
\begin{proof}
	\emph{Necessity.}
	Let $X$ be a stationary r.v. in~\eqref{eq:physical-family},
	with mean zero and variance one, and let $\lambda,W$ be as in
	Theorem~\ref{thm:stationarity}. Define
	\[
	L=B-A,\qquad Y=\frac{X-c}{L},\qquad
	p=\frac{c-A}{L},\qquad r=\frac{B-c}{L}=1-p.
	\]
	This transformation sends the support endpoints $A,B$ to $-p,r$
	and the kink $c$ to zero. The density of $Y$ consequently has
	the form in the statement, with logarithmic slopes
	\[
	b=Lu,\qquad -q=Lv.
	\]
	In particular, $b+q=L(u-v)>0$.
	
	The cutoffs $-a,a$ are transformed to $-t_L,t_R$, where
	\[
	t_L=\frac{a+c}{L},\qquad t_R=\frac{a-c}{L}.
	\]
	The inequalities $A<-a<c<a<B$, supplied by
	Theorem~\ref{thm:stationarity}, imply
	$0<t_L<p$ and $0<t_R<r$.
	Since
	\[
	x-A=L(y+p),\qquad x-B=L(y-r),
	\]
	putting $\kappa=\lambda L^2$ gives
	\begin{equation}\label{eq:rescaled-stationary-kernel}
		\widetilde W(y):=W(c+Ly)
		=\ind_{(-t_L,t_R)}(y)-\kappa(y+p)(r-y).
	\end{equation}
	At the kink, $W(c)=\widetilde W(0)=1-\kappa pr<0$, so
	$\kappa>1/(pr)$.
	
	Write $f_Y$ for the density of $Y$. Because $x=c+Ly$,
	the two zero integrals involving $1,x$ on each support piece
	are equivalent to the corresponding zero integrals involving
	$1,y$. Thus~\eqref{eq:orthogonality} becomes
	\begin{equation}\label{eq:rescaled-zero-moments}
		\int_{-p}^{0}y^j\widetilde W(y)f_Y(y)\,dy
		=
		\int_{0}^{r}y^j\widetilde W(y)f_Y(y)\,dy
		=0,\qquad j=0,1.
	\end{equation}
	On the left, substitute $z=-y$ and use
	$f_Y(-z)\propto e^{-bz}$; on the right, substitute $z=y$
	and use $f_Y(z)\propto e^{-qz}$. By the definitions of $E_j,B_j$,
	the resulting equations are
	\[
	E_j(b,t_L)=\kappa B_j(p,b),\qquad
	E_j(q,t_R)=\kappa B_j(r,q),\qquad j=0,1.
	\]
	Theorem~\ref{thm:side-inverse} therefore identifies
	\[
	b=b(p,\kappa),\quad q=b(r,\kappa),\quad
	t_L=t(p,\kappa),\quad t_R=t(r,\kappa).
	\]
	If the same density of $Y$ was defined in the statement using a parameter
	$\kappa_0$, then
	$b(p,\kappa_0)=b=b(p,\kappa)$. Strict decrease of
	$b(p,\cdot)$ gives $\kappa_0=\kappa$, so that parameter agrees with $\lambda L^2$.
	
	Finally, since $\E X=0$ and $\Var(X)=1$,
	\[
	m=\E Y=-\frac cL,\qquad s=\sqrt{\Var(Y)}=\frac1L.
	\]
	Hence
	\[
	m-as=-t_L,\qquad m+as=t_R.
	\]
	Adding and subtracting these identities gives
	\eqref{eq:two-scalar}.
	
	\emph{Sufficiency.}
	Conversely, suppose the parameters defined in the statement satisfy
	$b+q>0$ and~\eqref{eq:two-scalar}. Standardize $Y$ by setting
	\[
	X=\frac{Y-m}{s},\qquad
	A=\frac{-p-m}{s},\qquad B=\frac{r-m}{s},\qquad
	c=-\frac ms.
	\]
	The density of $X$ belongs to~\eqref{eq:physical-family},
	since its two logarithmic slopes have positive difference
	$s(b+q)$.
	
	Define $\widetilde W$ by the right-hand side of
	\eqref{eq:rescaled-stationary-kernel}, and put
	$\beta=\kappa s^2>0$. The cutoff identities
	$m-as=-t_L$ and $m+as=t_R$ give
	\[
	\widetilde W(m+sx)
	=\ind_{(-a,a)}(x)+\beta(x-A)(x-B).
	\]
	The two instances of~\eqref{eq:side-two} imply
	\eqref{eq:rescaled-zero-moments}. Reversing the affine change
	of variables transforms these into the four identities
	\eqref{eq:orthogonality} for the density
	$f_X(x)=sf_Y(m+sx)$ and the function
	$\ind_{(-a,a)}+\beta(x-A)(x-B)$.
	The converse in Theorem~\ref{thm:stationarity} therefore proves
	that $X$ is stationary. Both tails are active because
	\[
	-p<-t_L<0<t_R<r.
	\]
	
	Reflection exchanges $p,r$, the rates $b,q$, and the cutoffs
	$t_L,t_R$. When $p=r=1/2$, uniqueness in Theorem~\ref{thm:side-inverse}
	gives $b=q$ and $t_L=t_R$, proving the symmetry assertion.
\end{proof}

\subsection{A bounded parameter domain}\label{sec:domain}

Theorem~\ref{thm:two-equations} represents stationary candidates by
the parameters $p$ and $\kappa$. The left and right support pieces
of the auxiliary r.v. $Y$ have lengths $p$ and $r=1-p$, respectively.
The parameter $\kappa>1/(pr)$ determines the rates
$b=b(p,\kappa)$ and $q=b(r,\kappa)$ through
Theorem~\ref{thm:side-inverse}. We now obtain bounds on these
parameters that hold for every threshold $a>0$.

Use the positive quantity $\omega$ from
\eqref{eq:side-auxiliary-quantities} in place of $\kappa$:
\begin{equation}\label{eq:omega-definition}
 \kappa=\frac{1+\omega}{p(1-p)}.
\end{equation}
The boundary $\omega=0$ corresponds to the excluded equality
$\kappa=1/\{p(1-p)\}$ in Theorem~\ref{thm:side-inverse}.

\begin{lemma}[Ordering of the two sides]\label{lem:monotone}
For a genuine asymmetric stationary r.v. with both tails active,
reflect if necessary so that $p<r=1-p$. Then
\begin{equation}\label{eq:asymmetric-order}
 b>q,\qquad t_R-t_L>r-p,\qquad
 m>\delta:=\frac12-p>0.
\end{equation}
The first inequality and $b+q>0$ imply $b>0$.
\end{lemma}
\begin{proof}
Fix $\kappa$. For each $\ell\in[p,r]$, let
$b(\ell,\kappa)$ and $t(\ell,\kappa)$ be the unique rate and
cutoff supplied by Theorem~\ref{thm:side-inverse} for a support
piece of length $\ell$. These functions are defined throughout because
$\ell(1-\ell)\ge pr$ and $\kappa pr>1$.
Integrating~\eqref{eq:side-derivatives} gives $b>q$ and
$t_R-t_L>r-p$. Stationarity in~\eqref{eq:two-scalar} then gives
$m=(t_R-t_L)/2>(r-p)/2=\delta$.
Finally, $b\le0$ would imply $q<b\le0$, contradicting $b+q>0$.
\end{proof}

The auxiliary r.v. $Y$ in Theorem~\ref{thm:two-equations}
has logarithmic density slope $b$ on $(-p,0)$ and $-q$ on
$(0,r)$. Concavity with a strict slope change at zero requires
$b>-q$, or equivalently $b+q>0$.

To compare $b(p,\kappa)$ with zero, we consider the side
equations~\eqref{eq:side-two} with $b=0$. The density on this
support piece is then constant. Define the corresponding
parameter and cutoff by
\begin{equation}\label{eq:zero-rate-reconstruction}
 \kappa_{\mathrm z}(p):=\frac{6(2-p)}{p(3-2p)^2},\qquad
 t_0(p):=\frac{p(2-p)}{3-2p}\in(0,p).
\end{equation}

\begin{corollary}[A universal bounded parameter rectangle]
\label{cor:universal-rectangle}
For every $a>0$, each isotropic genuine two-piece stationary r.v.
with both tails active can, after reflection, be represented by
\begin{equation}\label{eq:universal-rectangle}
 0<p\le\frac12,\qquad 0<\omega<\frac13,\qquad
 \kappa=\frac{1+\omega}{p(1-p)}.
\end{equation}
More precisely, the condition $b+q>0$ implies
\begin{equation}\label{eq:zero-rate-kappa-bound}
 \kappa<\kappa_{\mathrm z}(p).
\end{equation}
The function $\kappa_{\mathrm z}$ decreases on $(0,1/2]$, so
$p\ge1/4$ also gives $\kappa<\kappa_{\mathrm z}(1/4)=168/25$.
\end{corollary}
\begin{proof}
Reflect so that $p\le r=1-p$.
Lemma~\ref{lem:monotone} and uniqueness at $p=r$ give $b\ge q$;
hence $b+q>0$ implies $b>0$.
At rate zero, the side equations~\eqref{eq:side-two} reduce to
$t=\kappa B_0(p,0)$ and $t^2/2=\kappa B_1(p,0)$.
Direct integration gives $\kappa=\kappa_{\mathrm z}(p)$ and
$t=t_0(p)$, as defined in~\eqref{eq:zero-rate-reconstruction}.
Moreover,
\begin{equation}\label{eq:kappa-product-range}
 p(1-p)\kappa_{\mathrm z}(p)=\frac32\left\{1-\frac1{(3-2p)^2}\right\}
 \in[9/8,4/3),\qquad 0<p\le1/2.
\end{equation}
Thus $\kappa_{\mathrm z}(p)$ lies in the inverse domain, and
uniqueness gives $b(p,\kappa_{\mathrm z}(p))=0$.
Since $b(p,\kappa)$ decreases strictly with $\kappa$
by~\eqref{eq:side-derivatives},
$b>0$ forces $\kappa<\kappa_{\mathrm z}(p)$.
Combining this with~\eqref{eq:kappa-product-range} yields
$1<\kappa p(1-p)<4/3$, or $0<\omega<1/3$.
Finally, $p(1-p)\kappa_{\mathrm z}(p)$ decreases with $p$ in
\eqref{eq:kappa-product-range}, while $p(1-p)$ increases.
Hence $\kappa_{\mathrm z}$ decreases, proving the remaining bound.
\end{proof}

For fixed $0<p\le1/2$, the proof of
Theorem~\ref{thm:side-inverse} in Appendix~\ref{app:side-inverse} shows that
\begin{equation}\label{eq:reconstruction-boundary-limit}
	b\left(p,\frac{1+\omega}{p(1-p)}\right)\longrightarrow+\infty
	\qquad\text{as }\omega\downarrow0.
\end{equation}
Thus the rate $b(p,\kappa)$ requires separate estimates near
$\omega=0$. We next exclude short support pieces using the
stationarity equation $\mathcal F(p,\kappa)=0$ from~\eqref{eq:two-scalar}.

\begin{proposition}[Exclusion of a short support piece]
	\label{prop:short-piece}
	In the parametrization of Theorem~\ref{thm:two-equations}, if
	$0<p\le1/4$ and $b+q>0$, then
	\begin{equation}\label{eq:short-piece-F-bound}
		\mathcal F(p,\kappa)>\frac18.
	\end{equation}
	Consequently, every isotropic genuine two-piece stationary r.v.
	with both tails active satisfies, after reflection,
	\[
	\frac14<p\le\frac12,\qquad 0<\omega<\frac13.
	\]
\end{proposition}

The proof of~\eqref{eq:short-piece-F-bound} is given in
Appendix~\ref{app:short-piece}. This bound is incompatible with
$\mathcal F(p,\kappa)=0$, which excludes $p\le1/4$ for stationary candidates.

\section{Exclusion of asymmetric candidates and completion of the proof}\label{sec:exclusion}

We exclude the remaining asymmetric stationary densities by an analytical steep-slope estimate and a direct comparison with two explicit distributions. A single interval calculation covers the bounded parameter rectangle.

\subsection{Monotonicity and exclusion of steep slopes}\label{sec:steep}

We use the rates $b,q$, cutoffs $-t_L,t_R$, and auxiliary r.v. $Y$
defined in Theorem~\ref{thm:two-equations}, with $r=1-p$,
$m=\E Y$, and $\omega>0$ as in~\eqref{eq:omega-definition}.

\begin{lemma}[The right side in boundary coordinates]\label{lem:right}
For $0<p<1/2$, put $r=1-p$ and $\kappa=(1+\omega)/(pr)$.
The right-side functions $q=b(r,\kappa)$ and $t_R=t(r,\kappa)$
extend smoothly to $\omega=0$. On $\omega\ge0$, $q$ increases
with $p$ and decreases with $\omega$, whereas $t_R$ decreases
with $p$ and increases with $\omega$. At $p=1/2$, these functions
are continuous for $\omega>0$.
\end{lemma}
\begin{proof}
The smooth boundary extension for right length $r>1/2$ is
proved in Appendix~\ref{app:side-inverse}.
At fixed $\omega$, increasing $p<1/2$ decreases both $r=1-p$
and $\kappa=(1+\omega)/(p(1-p))$.
The derivative signs in~\eqref{eq:side-derivatives} therefore
make $q$ increase and $t_R$ decrease.
At $\omega=0$, the length derivative of the rate is zero,
but its $\kappa$ derivative remains strictly negative, so
the same strict monotonicity holds there.
At fixed $p$, increasing $\omega$ increases $\kappa$,
which decreases $q$ and increases $t_R$.
Continuity at $p=1/2$, $\omega>0$, follows from smoothness
inside the inverse domain.
\end{proof}

Corollary~\ref{cor:universal-rectangle} and
Proposition~\ref{prop:short-piece} put every remaining asymmetric
stationary candidate, after reflection, in
\begin{equation}\label{eq:rectangle}
 \frac14<p<\frac12,\qquad
 4<\kappa<\frac{168}{25},\qquad \omega>0.
\end{equation}
The lower bound follows from $\kappa p(1-p)>1$.

\begin{theorem}[Steep-slope exclusion]\label{thm:steep}
	There is no isotropic genuine asymmetric two-piece stationary r.v.
	with both tails active whose parameters satisfy~\eqref{eq:rectangle}
	and whose right rate satisfies $q\ge60$.
\end{theorem}

In the case excluded by Theorem~\ref{thm:steep},
\eqref{eq:asymmetric-order} also gives $b>q\ge60$.
The proof is presented in Appendix~\ref{app:steep}.

\subsection{The direct comparison certificate}\label{sec:certificate}

For $p\in(0,1)$, put $r=1-p$ and take $\kappa>1/(pr)$.
Theorem~\ref{thm:side-inverse} determines the rates and cutoff
distances
\[
 b=b(p,\kappa),\qquad q=b(r,\kappa),\qquad
 t_L=t(p,\kappa),\qquad t_R=t(r,\kappa).
\]
For $b+q>0$, let $Y$ have the density specified in
Theorem~\ref{thm:two-equations}. Its support is $(-p,r)$, its
kink is at zero, and its density is proportional to $e^{by}$
on the left and $e^{-qy}$ on the right. The two cutoffs are
$-t_L\in(-p,0)$ and $t_R\in(0,r)$.

For integers $j\ge0$, introduce $L_j,R_j$ and write the
normalization and moment formulas as
\begin{equation}\label{eq:certificate-moments}
 L_j=E_j(b,p),\qquad R_j=E_j(q,r),\qquad Z=L_0+R_0,
 \qquad m=\frac{R_1-L_1}{Z},\quad
 s^2=\frac{L_2+R_2}{Z}-m^2.
\end{equation}
Here $Z$ is the integral of the two unnormalized exponential
pieces, while $m=\E Y$ and $s^2=\Var(Y)$.
Define the probability outside the interval $(-t_L,t_R)$ by
\begin{equation}\label{eq:certificate-tail}
 \beta(p,\kappa)
 :=\Pp(Y\le-t_L\ \text{or}\ Y\ge t_R)
 =\frac{L_0-E_0(b,t_L)+R_0-E_0(q,t_R)}{Z}.
\end{equation}
Recall $\mathcal F,\mathcal A$ from~\eqref{eq:two-scalar}.
The condition $\mathcal F(p,\kappa)=0$ means that the midpoint
of $(-t_L,t_R)$ is $m$; its half-length is then
$s\mathcal A(p,\kappa)$. Consequently,
\begin{equation}\label{eq:certificate-standardized-tail}
 \beta(p,\kappa)=
 \Pp\left(\left|\frac{Y-m}{s}\right|\ge\mathcal A(p,\kappa)\right)
 \qquad\text{when }\mathcal F(p,\kappa)=0.
\end{equation}

We compare this probability with two explicit distributions.
The quantity $S(5,a)$ is the two-sided tail probability of the
symmetric density in~\eqref{eq:symmetric-density} with parameter
$5$, whereas $T(-5,a)$ is the upper-tail probability of the
standardized truncated exponential in~\eqref{eq:truncated-exponential}
with parameter $-5$. Since a two-sided tail contains the upper
tail, the largest two-sided probability in the log-concave
density class is at least each of these quantities.

For their explicit evaluation, put
$\varepsilon_5=e^{-5}$, $h_5=1-\varepsilon_5$, and
\[
 c_5=\sqrt{2-35\varepsilon_5/h_5},\qquad
 d_5=1-5\varepsilon_5/h_5,\qquad
 v_5=\sqrt{1-25\varepsilon_5/h_5^2}.
\]
Thus $c_5=5\sqrt{v(5)}$, $d_5=5m_{-5}$, and $v_5=5s_{-5}$
are positive. The formulas for the two families give
\begin{equation}\label{eq:fixed-competitors}
 \begin{aligned}
 B_5(a)&:=\max\{S(5,a),T(-5,a)\}\\
 &=\frac1{h_5}\max\{0,e^{-c_5a}-\varepsilon_5,
                         e^{-d_5-v_5a}-\varepsilon_5\}
 \le\max\{\Psi(a),\phi(a)\},\qquad a\ge0.
 \end{aligned}
\end{equation}
Both comparison probabilities are nonincreasing in $a$.
By~\eqref{eq:certificate-standardized-tail}, a parameter pair
with $\mathcal F=0$ and $\beta<B_5(\mathcal A)$ cannot describe
a global maximizer at threshold $\mathcal A$: one of the two
explicit distributions has a strictly larger two-sided tail.

\begin{proposition}[Finite comparison certificate]\label{prop:certificate}
For every parameter pair $(p,\omega)$ satisfying
\begin{equation}\label{eq:certificate-rectangle}
 \frac14<p<\frac12,\qquad 0<\omega<\frac13,\qquad
 \kappa=\frac{1+\omega}{p(1-p)},\qquad b+q>0,\qquad
 \mathcal F(p,\kappa)=0,
\end{equation}
with $b,q,t_L,t_R$ as in Theorem~\ref{thm:two-equations}, the
accompanying program uses rigorous interval arithmetic to
establish at least one of
\[
 q\ge60,\qquad
 \beta(p,\kappa)<B_5\bigl(\mathcal A(p,\kappa)\bigr).
\]
\end{proposition}

For these parameters, $b+q>0$ gives the additional bound on
$\kappa$ in~\eqref{eq:rectangle}, by
Corollary~\ref{cor:universal-rectangle}. Thus
Theorem~\ref{thm:steep} excludes the first alternative for a
stationary density. The second excludes global maximality by
\eqref{eq:fixed-competitors}. Together they exclude every
remaining asymmetric maximizer.

The program covers the closed rectangle
$[1/4,1/2]\times[0,1/3]$ in the parameters $(p,\omega)$, with
outward-rounded initial bounds. Its conclusions concern the
points satisfying~\eqref{eq:certificate-rectangle}; boxes may
also touch the excluded boundaries $p=1/2$ or $\omega=0$.
On each box, interval bounds are used to prove either that no
point satisfies~\eqref{eq:certificate-rectangle}, or that every
such point satisfies one of the two alternatives in
Proposition~\ref{prop:certificate}. A box containing no possible
candidate is discarded; otherwise these alternatives must be
verified, or the box is bisected. The tests for the absence of
zeros of $\mathcal F$ use direct interval bounds or Rolle's
theorem. Appendix~\ref{app:certificate-proof} proves the bounds
and tests, including those needed as $\omega\downarrow0$.
Table~\ref{tab:counts} records the complete run, with no
unresolved boxes.

\begin{table}[ht]
\centering\small
\begin{tabular}{lr}
\toprule
Outcome & Number of boxes\\
\midrule
Processed & 54697\\
Bisected & 27348\\
Concavity excluded & 57\\
$\mathcal F\ne0$ by direct enclosure & 17757\\
Strict competitor comparison & 6306\\
$q\ge60$ & 43\\
$\mathcal F\ne0$ by Rolle's theorem & 3186\\
Unresolved & 0\\
\bottomrule
\end{tabular}
\caption{Exhaustive verification on one parameter rectangle.
The five rejection outcomes account for all 27349 terminal boxes.
A second run using a different splitting ratio processed 60101 boxes,
again with no unresolved boxes.}
\label{tab:counts}
\end{table}
\FloatBarrier

\subsection{Completion of the proof and sharpness}\label{sec:assembly}

We can now finish the proof of the main theorem. The one-piece and symmetric cases follow from the component inequalities; the interval certificate excludes the remaining asymmetric case.

\begin{proof}[Proof of Theorem~\ref{thm:main}]
\emph{The lower bound.} The cited results in Propositions~\ref{prop:one-sided} and~\ref{prop:symmetric}
give the one-sided assertions and identify $\Theta_{\rm sym}=\Psi$.
The lower bound $\Theta(a)\ge\Psi(a)$ follows by restricting to
symmetric r.v.'s. Also $\Pp(|X|\ge a)\ge\Pp(X\ge a)$ for every $X$,
so $\Theta(a)\ge\phi(a)$. The case $a=0$ is now immediate.

\emph{Reduction of an extremizer.} Fix $a>0$. Proposition~\ref{prop:localization}, with $b=a$, supplies an
attaining one- or two-piece log-affine density for $\Theta(a)$.
If a tail is inactive, its value is at most $\phi(a)$.
Otherwise Proposition~\ref{prop:bounded-support} gives compact support.
The one-piece case is covered by Proposition~\ref{prop:affine-face} and
$B_{\rm U}(a)\le\Psi(a)$. A symmetric two-piece r.v. is covered by
Proposition~\ref{prop:symmetric}.

\emph{The asymmetric case.} Suppose a genuine asymmetric two-piece
r.v. attains the maximum with both tails active.
Its shape parameters can vary in both directions, so
Theorem~\ref{thm:stationarity} applies. The parameterization in
Theorem~\ref{thm:two-equations}, reflection, and
Proposition~\ref{prop:short-piece} put it in
\eqref{eq:certificate-rectangle}, with $\mathcal A=a$.
Proposition~\ref{prop:certificate} gives $q\ge60$ or
$\beta<B_5(a)$. The first alternative contradicts
Theorem~\ref{thm:steep}; the second contradicts global maximality
by~\eqref{eq:fixed-competitors}. This proves the upper bound
in~\eqref{eq:main-identity}.

\emph{Sharpness.} Finally, both scalar maxima are attained in their compactified families.
If $\Psi(a)\ge\phi(a)$, a maximizing symmetric r.v. attains
$\Theta(a)$. If $\phi(a)\ge\Psi(a)$, choose a one-sided maximizing
r.v. $Z_\theta$. Its two-sided tail is at least $\phi(a)$ and at most
the proved bound $\phi(a)$, hence equals it. This proves pointwise
sharpness. Affine standardization and reflection give
\eqref{eq:sharp-one}--\eqref{eq:sharp-two} for the original variable.
\end{proof}

\section{Sharp one-sided inequalities for log-concave distribution functions}
\label{sec:cdf}

Log-concavity of the CDF gives a larger class than log-concavity
of the density. Examples with finite positive variance include
lognormal distributions, gamma and Weibull distributions with shape
parameter in $(0,1)$, and Pareto distributions with shape parameter
greater than $2$~\cite{bagnoli2005}. We recall the sharp one-sided
bounds from the quantile inequalities of Rychlik~\cite{rychlik2003};
Section~\ref{sec:cdf-two-sided} treats the two-sided problem.

Throughout these two sections, $X$ has mean $\mu$, variance
$\sigma^2\in(0,\infty)$, and a log-concave CDF
$F(x)=\Pp(X\le x)$: $\log F$ is concave on $\{F>0\}$.
Such a law is absolutely continuous apart from a possible atom
at a finite left support endpoint, which lies below the mean
\cite[Section~2]{goroncy2025}. We allow this atom; in particular,
there are no atoms at or above $\mu$.

For $0<t<1$, define
\begin{equation}\label{eq:cdf-functions}
 D(t)=t-\log t-1,\qquad V(t)=1+2t\log t-t^2,\qquad
 A(t)=\frac{\sqrt{V(t)}}{D(t)}.
\end{equation}
The inequality $\log t<t-1$ gives $D(t)>0$.
Since $D$ is strictly convex and $D(1)=0$,
\begin{equation}\label{eq:cdf-central-moment-comparison}
 D(t)>0,\qquad
 0<V(t)=2\int_t^1D(u)\,du<(1-t)D(t)<D(t).
\end{equation}
Moreover,
\begin{equation}\label{eq:cdf-A-monotonicity}
 A'(t)=\frac{(1-t)^2-t\log^2t}
 {t\sqrt{V(t)}D(t)^2}>0.
\end{equation}
Positivity follows by putting $u=-\log t>0$ and using
$2\sinh(u/2)>u$. The endpoint limits are $A(0+)=0$ and
$A(1-)=\infty$, so $A^{-1}$ is defined on $(0,\infty)$.
Set
\begin{align}
 L(a)&=A^{-1}(1/a),&&a>0,\label{eq:cdf-left-profile}\\
 R(a)&=1-\exp\{a\sqrt{V(t_a)}+t_a-1\},\qquad
 t_a=A^{-1}(a),&&a>0,\label{eq:cdf-right-profile}
\end{align}
with $L(0)=1$ and $R(0)=1-e^{-1}$.

\begin{theorem}[Distinct sharp one-sided inequalities]
	\label{thm:cdf-one-sided}
	If $X$ has a log-concave CDF, mean $\mu$, and variance
	$\sigma^2\in(0,\infty)$, then
	\begin{equation}\label{eq:cdf-one-sided}
		\Pp(X\le\mu-a\sigma)\le L(a),\qquad
		\Pp(X\ge\mu+a\sigma)\le R(a),\qquad a>0.
	\end{equation}
	Both bounds are sharp and attained for every $a>0$.
	The upper-tail bound also holds and is attained at $a=0$.
	For the lower tail, $L(0)=1$ is the supremum of $\Pp(X\le\mu)$
	over this class, but no nonconstant r.v. attains this value.
\end{theorem}

Let $U$ be uniform on $(0,1)$ and put $S=\log U$, so $S$ has
density $e^s$ on $(-\infty,0)$. The logarithmic quantile
\begin{equation}\label{eq:cdf-log-quantile}
 Q(s)=\inf\{x:F(x)\ge e^s\},\qquad -\infty<s<0,
\end{equation}
is nondecreasing and convex, and $Q(S)$ has CDF $F$
\cite[Section~2]{goroncy2025}.

\begin{proof}[Derivation from the quantile bounds]
For continuous $F$, Rychlik~\cite[Proposition~4]{rychlik2003},
applied to $-X$, gives $a\le D(q)/\sqrt{V(q)}$ when
$q=F(\mu-a\sigma)>0$, hence $q\le L(a)$.
Faridafshin, Grechuk, and Naess~\cite[Appendix~A]{fgn2017}
give the lower-tail inequality including endpoint atoms.\footnote{That
appendix asserts that the two tail formulations ``yield identical
results.'' Reflection instead gives a log-concave survival function;
the CDF class has the distinct profiles $L$ and $R$.}

For the upper tail, apply Rychlik~\cite[Theorem~1]{rychlik2003}
to $Q(S_M)+\delta S_M$, where $S_M$ has the conditional law
of $S$ given $S>-M$, and $M,\delta>0$. Its transform relative
to the reference $S_M$ is convex and strictly increasing.
Let $\delta\downarrow0$ and then $M\to\infty$; quantiles and
the first two moments converge. His equations (2.6)--(2.7),
with reference cutoff $\log t$, then give
\begin{equation}\label{eq:cdf-rychlik-quantile}
 p_t=\exp\{t-1+V(t)/D(t)\},\qquad
 Q(\log p_t)\le\mu+\sigma A(t).
\end{equation}
Taking $t=t_a$ yields $F(\mu+a\sigma)\ge p_{t_a}=1-R(a)$.
The upper cutoff is atomless, proving the upper-tail inequality.

The equality laws from the cited results are the standardized
variables
\begin{equation}\label{eq:cdf-extremizer}
 \widehat Z_t=\frac{1-t-\min\{E,-\log t\}}{\sqrt{V(t)}},
 \qquad E\sim\Exp(1),\quad 0<t<1,
\end{equation}
with $t=L(a)$ for the lower bound and $t=t_a$ for the upper
bound. Include the limit $\widehat Z_0=1-E$.
Continuity at the mean gives the upper bound at $a=0$,
attained by $1-E$. Finally,
$\Pp(\widehat Z_t\le0)=e^{t-1}\to1$ as $t\uparrow1$;
the lower supremum is unattained since $X\le\E X$ almost
surely forces $X$ to be constant.
\end{proof}

For a log-concave survival function, reflection interchanges the bounds:
\begin{equation}\label{eq:cdf-reflection}
 \Pp(X\le\mu-a\sigma)\le R(a),\qquad
 \Pp(X\ge\mu+a\sigma)\le L(a),\qquad a>0.
\end{equation}
Indeed, the closed survival function $S_X(x)=\Pp(X\ge x)$
satisfies $F_{-X}(y)=S_X(-y)$. The strict survival function gives
the same log-concavity class, since each version is a pointwise
limit of translates of the other.

\section{Two-sided inequalities for log-concave CDFs}
\label{sec:cdf-two-sided}

For each pair of positive deviation parameters,
	an extremizer can be chosen whose logarithmic CDF has at most
	two increasing affine pieces before becoming constant, with an
	atom at a finite left support endpoint.
We first state the sharp inequality for unequal deviations.
A polygonal quantile comparison locates the endpoint of a genuine
two-piece maximizer when both tails are active. This gives a further
two-parameter reduction; for equal deviations the two probability
parameters yield the explicit formula below.

In this section, a tail is \emph{active} if it has positive
probability, including when the lower tail consists of an endpoint atom.

Barlow and Marshall~\cite[Sections~2--3]{barlow1967} developed
reductions of interval-probability problems to exponential extremal
families for nonnegative random variables under a single generalized
moment constraint. Theorems~\ref{thm:cdf-two-sided}
and~\ref{thm:cdf-two-parameter} impose both the mean and variance
and allow distributions on the whole real line.

\subsection{An explicit sharp bound with at most three parameters}

Let $\mathcal P$ be the set of parameter tuples
	$\eta=(c,(u_i)_{i=1}^m,(\lambda_i)_{i=1}^m)$ satisfying
\[
m\in\{1,2\},\qquad
c<u_1<\cdots<u_m=0,\qquad
\lambda_i>0,\qquad
\sum_{i=1}^m\lambda_i=1.
\]
For $\eta\in\mathcal P$, set
\begin{equation}\label{eq:cdf-finite-family}
	G_\eta(x)=
	\begin{cases}
		0,&x<c,\\
		\displaystyle\exp\left\{-\sum_{i=1}^m
		\lambda_i(u_i-x)_+\right\},&x\ge c.
	\end{cases}
\end{equation}
Let $Y_\eta$ have CDF $G_\eta$. This is a nondegenerate
	distribution supported on $[c,0]$, with an atom of mass
	$G_\eta(c)$ at $c$ and no other atom.
	Its CDF is log-concave because
	$-\log G_\eta$ is a sum of convex hinges on $[c,\infty)$,
	extended by $+\infty$ to the left.

The knots $u_i$ are the breakpoints of $\log G_\eta$, with slope
decreases $\lambda_i$. The normalizations fix the upper endpoint and
the initial logarithmic slope, removing location and scale. Thus the
families with $m=1,2$ have one and three free parameters, respectively.

We compute the means and variances by integrating the CDFs.
Define
\begin{equation}\label{eq:cdf-finite-moments}
	\begin{aligned}
		I_j(\eta)&=\int_c^0 x^jG_\eta(x)\,dx,
		&&j=0,1,\\
		m_\eta&=\E Y_\eta=-I_0(\eta),\\
		s_\eta^2&=\Var(Y_\eta)
		=-2I_1(\eta)-I_0(\eta)^2>0.
	\end{aligned}
\end{equation}
Here $s_\eta$ denotes the positive standard deviation.
	The CDF integrals in~\eqref{eq:cdf-finite-moments} include the endpoint atom automatically.

To evaluate the integrals, put $u_0=c$. On each interval
$(u_{i-1},u_i)$, $i=1,\ldots,m$,
\begin{equation}\label{eq:cdf-piecewise-exponential}
	k_i=\sum_{j=i}^m\lambda_j>0,\qquad
	b_i=-\sum_{j=i}^m\lambda_ju_j,\qquad
	G_\eta(x)=e^{k_ix+b_i}.
\end{equation}
The moment integrals are elementary on each piece.

For $a,b>0$, define
\begin{equation}\label{eq:cdf-sharp-profile}
	\Gamma(a,b)=\max_{\eta\in\mathcal P}
	\left\{
	G_\eta(m_\eta-a s_\eta)
	+1-G_\eta(m_\eta+b s_\eta)
	\right\}.
\end{equation}
This is the standardized two-sided tail probability. The lower term
counts any endpoint atom; the upper cutoff is above the mean and hence
atomless. Section~\ref{sec:cdf-reduction-proof} proves attainment in this
family. The objective is elementary and uses at most three parameters.

Here \emph{genuine two-piece} means that the two intervals have
positive length and their positive logarithmic CDF slopes are distinct.

\begin{theorem}[Sharp two-sided CDF inequality]
	\label{thm:cdf-two-sided}
	For every $X$ with log-concave CDF, mean $\mu$, and variance
	$\sigma^2\in(0,\infty)$, and every $a,b>0$,
	\begin{equation}\label{eq:cdf-sharp-two-sided}
		\Pp(X\le\mu-a\sigma\ \text{or}\ X\ge\mu+b\sigma)
		\le\Gamma(a,b).
	\end{equation}
	This bound is attained for every pair $(a,b)$, and
	$0<\Gamma(a,b)<1$. Every genuine two-piece attaining law
	with both tails active has its endpoint atom at $\mu-a\sigma$
	and its internal junction at or below $\mu+b\sigma$.
	Setting $b=a$ gives the sharp equal-deviation bound
	\[
	\Pp(|X-\mu|\ge a\sigma)\le\Gamma(a,a).
	\]
	Under the same moment assumptions, if $X$ has a
		log-concave survival function, the sharp bound
		in~\eqref{eq:cdf-sharp-two-sided} is $\Gamma(b,a)$.
		Thus the equal-deviation bound is the same for the two classes.
\end{theorem}

\subsection{An explicit two-parameter formula}

For equal deviations, use two probabilities as
	parameters: the mass $p$ of the left endpoint atom and the CDF
	value $q$ at the junction of the two increasing exponential pieces.
	Normalize the left endpoint to zero and the final logarithmic
	slope to one. Writing $r$ for the ratio of the final to the initial
	logarithmic slope, the two slopes are $1/r$ and $1$, with
	$0<r\le1$. When $r=1$, there is a single exponential piece,
	and $q$ marks an auxiliary interior split. Requiring the endpoint
	atom to lie at the lower deviation threshold after standardization
	determines $r$ from $p,q$, and $a$.

\begin{theorem}[Sharp two-parameter CDF bound]
	\label{thm:cdf-two-parameter}
	Let $X$ have a log-concave cumulative distribution function,
	mean $\mu=\E X$, and variance $\sigma^2=\Var X\in(0,\infty)$.
	Fix $a>0$, use $D,V$ from~\eqref{eq:cdf-functions},
	and define the parameter domain
	\begin{equation}\label{eq:cdf-probability-domain}
		\mathcal D_a=\left\{(p,q):0<p<q<1,\quad
		\frac{D(q)}{\sqrt{V(q)}}<a\le
		\frac{D(p)}{\sqrt{V(p)}}\right\}.
	\end{equation}
	For each $(p,q)\in\mathcal D_a$, compute
	\begin{align}
		u&=\log(q/p),\qquad w=q-p,\nonumber\\
		\alpha&=(u-w)^2-a^2(2w-2pu-w^2),\nonumber\\
		\beta&=D(q)\{u-(1+a^2)w\},\qquad
		\gamma=a^2V(q)-D(q)^2,
		\label{eq:cdf-probability-coefficients}\\
		r&=\frac{\gamma}{\beta+\sqrt{\beta^2+\alpha\gamma}},
		\qquad
		z=2D(q)+r(u-2w).
		\label{eq:cdf-probability-root}
	\end{align}
	The domain ensures $\gamma>0$.
		The radicand and denominator
		in~\eqref{eq:cdf-probability-root} are strictly positive,
		and the resulting ratio satisfies $0<r\le1$.

	The sharp inequality is
	\begin{equation}\label{eq:cdf-exact-two-parameter}
		\Pp(|X-\mu|\ge a\sigma)
		\le
		\sup_{(p,q)\in\mathcal D_a}
		\left\{p+
		\left[1-qe^{\min\{z,z/r\}}\right]_+\right\}.
	\end{equation}
	Only $p,q$ are optimization variables;
		all the quantities
		in~\eqref{eq:cdf-probability-coefficients}
		and~\eqref{eq:cdf-probability-root}
		are determined by $a,p,q$.
		The supremum equals $\Gamma(a,a)$, and equality is attained
		by some r.v. with log-concave CDF for every $a>0$.
		Attainment concerns the original class of distributions;
		the parameter supremum allows limits as $p\downarrow0$.
\end{theorem}

For each $(p,q)\in\mathcal D_a$, the distribution
with CDF~\eqref{eq:cdf-probability-family} and $r$ from
\eqref{eq:cdf-probability-root} has its endpoint atom
	at $-a$ after standardization, so its lower-tail probability
	is exactly $p$. In the normalization described at the beginning
	of this subsection, $z$ is the signed displacement of the upper
	cutoff from the junction. The minimum $\min\{z,z/r\}$ selects
	the appropriate exponential piece, and the bracketed term
	in~\eqref{eq:cdf-exact-two-parameter} is the upper-tail probability.

	Since $D/\sqrt V=1/A$ is strictly decreasing, the domain
	in~\eqref{eq:cdf-probability-domain} can equivalently be written as
	\[
	0<p\le L(a)<q<1.
	\]
	Its boundary $p=L(a)$ corresponds to $r=1$, the one-piece case.

For numerical evaluation, the one-sided boundary contribution
can be displayed separately in the equivalent identity
\begin{equation}\label{eq:cdf-boundary-decomposition}
	\Gamma(a,a)=
	\max\left\{R(a),\
	\sup_{(p,q)\in\mathcal D_a}
	\left(p+\left[1-qe^{\min\{z,z/r\}}\right]_+\right)\right\}.
\end{equation}
The contribution $R(a)$ is already contained in the parameter
supremum, as proved in Section~\ref{sec:cdf-two-parameter-proof}:
an active lower tail is handled by Lemma~\ref{lem:cdf-one-piece},
and an inactive lower tail by the limit $p\downarrow0$.

\subsection{Proof of the finite-dimensional reduction}
\label{sec:cdf-reduction-proof}

We use the logarithmic quantile~\eqref{eq:cdf-log-quantile} and
the variable $S=\log U$ from Section~\ref{sec:cdf}. The reduction
uses the following variance comparison, a special case of
convex-order comparisons~\cite[Section~1]{karlin1963}.

\begin{lemma}[A quantile crossing comparison]\label{lem:quantile-crossing}
Let $G,Q$ be continuous nondecreasing functions on $(-\infty,0)$
such that $G(S),Q(S)$ have finite second moments and the same mean.
Suppose that, for some $s_0\in(-\infty,0)$, $G(s)\ge Q(s)$
when $s<s_0$ and $G(s)\le Q(s)$ when $s>s_0$.
Then
\begin{equation}\label{eq:cdf-quantile-crossing}
 \Var(G(S))\le\Var(Q(S)),
\end{equation}
with equality only if $G=Q$.
\end{lemma}
\begin{proof}
If the difference has only one sign, equality of the means
forces $G=Q$. Otherwise let $v$ be their common value at a
crossing. Monotonicity gives
$(G-Q)(G+Q-2v)\le0$, strictly wherever $G\ne Q$.
Integrating and using $\E(G-Q)=0$ proves the assertion.
\end{proof}

\begin{lemma}[Polygonal quantile comparison]\label{lem:cdf-polygon}
Let $Q$ be a finite nondecreasing convex function on $(-\infty,0)$
such that $Q(S)$ has finite second moment. Fix $u<v<0$ with
$l=Q(u)<h=Q(v)$. If $Q$ is not affine on the whole half-line,
there is a continuous nondecreasing convex piecewise-affine function
$G$, constant on a left half-line and followed by at most two
pieces of positive slope, such that
\begin{equation}\label{eq:cdf-polygon-comparison}
 \E G(S)=\E Q(S),\quad
 \Var(G(S))\le\Var(Q(S)),\quad G(u)\le l,\quad G(v)=h.
\end{equation}
The variance inequality is strict unless $G=Q$.
If $G$ has two distinct positive slopes, its initial constant
value is $l$, $G(u)=l$, and the junction of the two increasing
pieces is at or before $v$.
\end{lemma}
\begin{proof}
Let $K(s)=h+d(s-v)$ be a supporting line, with $K\le Q$ and
$K(v)=h$, and
put $k=(h-l)/(v-u)$. Convexity gives $d\ge k>0$.
Consider the following continuous path of convex functions,
in the displayed order:
\begin{equation}\label{eq:cdf-polygon-path}
 \begin{aligned}
 &\max\{c,K(s)\},&&-\infty<c\le l,\\
 &\max\{l,l+j(s-u),K(s)\},&&0\le j\le k,\\
 &\max\{l,l+k(s-u),h+j(s-v)\},&&d\le j<\infty.
 \end{aligned}
\end{equation}
The last member of each of the first two families is the first
member of the next. Every member satisfies $G(u)\le l$ and
$G(v)=h$. Its mean varies continuously, starting in the limit
at $\E K(S)<\E Q(S)$ and tending to infinity, because
$\Pp(S>v)>0$. The starting inequality is strict since
$K\le Q$ and $Q$ is not affine. Hence some member has the
required mean.

Every member crosses $Q$ from above to below.
In the first family, it can exceed $Q$ only where $c>Q$.
In the second, it is at least $Q$ for $s\le u$; for $s>u$,
it exceeds $Q$ exactly when the nondecreasing secant slope
$(Q(s)-l)/(s-u)$ is less than $j$.
In the third, the chord inequality gives $G\ge Q$ for $s\le v$;
for $s>v$, the comparison is with the nondecreasing secant slope
$(Q(s)-h)/(s-v)$.
Lemma~\ref{lem:quantile-crossing} proves the variance assertions.
The first family has one positive slope. In the other two,
the initial constant is $l$ and $G(u)=l$ whenever two increasing
pieces are present. In the second family the final line has value
$h$ at $v$, while the middle line has value at most $h$ there;
in the third the increasing lines meet at $v$. Their junction
is therefore at or before $v$.
\end{proof}

For the one-piece comparisons, let $F_t$ be the CDF of
$\widehat Z_t$ in~\eqref{eq:cdf-extremizer}, with $F_0$ the CDF
of $1-E$. Explicitly,
\begin{equation}\label{eq:cdf-extremizer-cdf}
 F_t(x)=
 \begin{cases}
 0,&x<\ell_t,\\
 \exp\{\sqrt{V(t)}x+t-1\},&\ell_t\le x<h_t,\\
 1,&x\ge h_t,
 \end{cases}
 \qquad 0<t<1,
\end{equation}
where $\ell_t=-D(t)/\sqrt{V(t)}$ and
$h_t=(1-t)/\sqrt{V(t)}$. There is an atom of mass $t$ at
$\ell_t$ and no other atom.

\begin{lemma}[One-piece comparison]\label{lem:cdf-one-piece}
For $a,b>0$, define the two-sided probability
\[
 T_{a,b}(t)=F_t(-a)+1-F_t(b),\qquad 0\le t\le L(a),
\]
using the CDFs in~\eqref{eq:cdf-extremizer-cdf} and their limit
$F_0$. This is the parameter range where the lower tail is active.
It is continuous on $[0,L(a)]$ and strictly increasing on every
subinterval of $(0,L(a)]$ on which $b\ge a$ or $b/A(t)\ge1$.
In particular, if $b\ge a$ or $ab\ge1$, its maximum on
$[0,L(a)]$ occurs at $t=L(a)$, where the atom is at $-a$.
\end{lemma}
\begin{proof}
Put $v=\sqrt{V(t)}$ and $k=D(t)/v=1/A(t)$, so $v'=-k$
and $k\ge a$ on this range.
By~\eqref{eq:cdf-central-moment-comparison}, $k>v$, so both
$v$ and $e^{t-1}v$ strictly decrease.
The lower probability $P=e^{t-1-av}$ strictly increases.
If $bk\ge1$, the derivative of $e^{t-1+bv}$ is nonpositive;
thus $F_t(b)=\min\{1,e^{t-1+bv}\}$ is nonincreasing and
$T_{a,b}$ strictly increases.

If $b\ge a$, write the central probability as
\begin{equation}\label{eq:cdf-common-central}
 1-T_{a,b}(t)
 =\min\left\{1-P,\ e^{t-1}v\int_{-a}^{b}e^{vx}\,dx\right\}.
\end{equation}
The integral increases with $v$: pairing $x$ and $-x$ on
$[-a,a]$ gives $\int_{-a}^a xe^{vx}\,dx>0$, and the
remaining integral on $[a,b]$ is nonnegative.
Both entries of the minimum therefore strictly decrease with $t$.
Formula~\eqref{eq:cdf-common-central} also covers an upper cutoff
beyond the support. At $t=L(a)$ the endpoint atom is counted in $P$.
Continuity at $0$ and $L(a)$ follows from~\eqref{eq:cdf-extremizer-cdf}.
Finally, $ab\ge1$ implies $bk\ge1$ throughout the active range.
\end{proof}

\begin{proof}[Proof of Theorem~\ref{thm:cdf-two-sided}]
\emph{Attainment.}
Consider the centered laws with log-concave CDF and second moment
at most one, including the point mass at zero. The moment bound
gives tightness and uniform integrability of first moments, so
means pass to weak limits; second moments are lower semicontinuous.
The CDF class is weakly closed: its defining inequality passes
to the limit at triples of continuity points, and then at arbitrary
triples by shifting all three points to the right and using right
continuity. Thus this class is weakly compact.
The probability of the closed event $(-\infty,-a]\cup[b,\infty)$
is upper semicontinuous and attains a maximum. Its value is
positive, as shown by $1-E$, and dilation about zero gives a
variance-one maximizer. Its tail is strictly less than one:
the continuous quantile has interval support, with the mean
in its interior, and hence assigns positive mass to $(-a,b)$.

\emph{A polygonal maximizer.}
If only one tail of a maximizer is active, replace it by the
corresponding one-sided optimizer from
Theorem~\ref{thm:cdf-one-sided}. Its two-sided probability is
at least as large, so it is also a maximizer and has one
increasing exponential CDF piece and a finite left endpoint.

Suppose both tails are active and write $X=Q(S)$.
The wholly affine quantile, whose standardized law is $1+S$,
cannot maximize: Lemma~\ref{lem:cdf-one-piece} makes $T_{a,b}(t)$
strictly increase for sufficiently small $t>0$, since $A(t)\to0$.
Its limit at zero is the two-sided probability of $1+S$.

Now set $u=\log F(-a)$ and $v=\log F(b)$.
Both tails are active, so $-\infty<u<v<0$ and
$Q(u)=-a$, $Q(v)=b$, including an atom at $-a$.
Apply Lemma~\ref{lem:cdf-polygon} with these two values.
The centered law $G(S)$ has at least the original lower-tail
probability and exactly the original upper-tail probability,
and its standard deviation satisfies $0<\tau\le1$.
If $\tau<1$, dilation to variance one strictly increases its
upper tail: $b$ is an interior support point, and the interval
immediately below $b$ has positive mass. Neither tail decreases
under this dilation, contradicting maximality.
Thus $\tau=1$, and strictness in
Lemma~\ref{lem:quantile-crossing} gives $Q=G$.

Inverting the positive-slope pieces of $G$ gives at most two
increasing affine pieces of $\log F$. Its initial constant
part gives a finite left endpoint atom, and its limit at $s=0$
gives a finite upper endpoint.
Moreover, if there are two genuine pieces and both tails are
active, the lemma puts that atom exactly at $-a$ and
the internal junction at or below $b$.
A positive affine transformation moves the upper endpoint to
zero and normalizes the initial logarithmic CDF slope to one,
giving exactly~\eqref{eq:cdf-finite-family}.

Conversely, every $G_\eta$ in that family is admissible.
Its standardization has the tail probability in
\eqref{eq:cdf-sharp-profile}; the upper cutoff is above the mean
and cannot be the endpoint atom. This proves the formula,
attainment, and sharpness. Applying the result to $-X$
interchanges $a,b$ and proves the survival-function assertion.
\end{proof}

\subsection{An endpoint reduction for equal deviations}

The proof of Theorem~\ref{thm:cdf-two-sided} locates the left endpoint
of every genuine two-piece maximizer with both tails active.
For equal deviations, the $b=a$ case of Lemma~\ref{lem:cdf-one-piece}
supplies the remaining one-piece comparison.

\begin{proposition}[Location of the endpoint]\label{prop:cdf-endpoint}
For every $a>0$, the sharp value $\Gamma(a,a)$ is attained by
a mean-zero, variance-one r.v. with one or two increasing exponential
CDF pieces and a finite left endpoint $c\ge-a$.
If $c=-a$, its lower tail consists of the endpoint atom;
if $c>-a$, its lower tail is inactive.
\end{proposition}
\begin{proof}
Use the maximizer constructed in the proof of Theorem~\ref{thm:cdf-two-sided}.
If both tails are active and it has two genuine pieces,
Lemma~\ref{lem:cdf-polygon} puts its endpoint at $-a$.
If it has one piece and an active lower tail, apply
Lemma~\ref{lem:cdf-one-piece}. If only the lower tail is active,
the one-sided optimizer has its atom at $-a$.
Each replacement has at least the original probability and is
therefore still a maximizer. An inactive lower tail means $c>-a$.
\end{proof}

\subsection{Derivation of the two-parameter formula}\label{sec:cdf-two-parameter-proof}

Proposition~\ref{prop:cdf-endpoint} gives an attaining
	law whose lower tail is inactive or whose endpoint atom is at the
	lower threshold. We first parameterize the latter case and solve
	for the slope ratio from $a,p,q$. We then include the remaining
	case through a one-piece comparison or a boundary limit.

\begin{proof}[Proof of Theorem~\ref{thm:cdf-two-parameter}]
	We construct a family with its atom at zero and choose
		the slope ratio so that standardization moves this atom to $-a$.
	For $0<p<q<1$, put $u=\log(q/p)$ and $w=q-p$.
	For $0<r\le1$, define
	\begin{equation}\label{eq:cdf-probability-family}
		F_{p,q,r}(x)=
		\begin{cases}
			0,&x<0,\\
			pe^{x/r},&0\le x\le ru,\\
			qe^{x-ru},&ru\le x\le ru-\log q,\\
			1,&x\ge ru-\log q.
		\end{cases}
	\end{equation}
	This is a log-concave CDF with atom $p$ at zero and
		CDF value $q$ at the junction $ru$.
	Its two logarithmic slopes are $1/r$ and $1$.
	When $r=1$, the junction is an auxiliary split of a
		single exponential piece. Let $Y$ have this CDF, and write
		$m=\E Y$ and $s=\sqrt{\Var(Y)}>0$.
	Direct integration gives
	\begin{equation}\label{eq:cdf-probability-moments}
		m=D(q)+r(u-w),\qquad
		s^2=V(q)+2rwD(q)+r^2(2w-2pu-w^2).
	\end{equation}
	These formulas include the atom at zero.

Fix $p,q$ and use the same variable $S$ as in
\eqref{eq:cdf-log-quantile}. Put
\[
 H=(S-\log q)_+,\qquad B=\min\{u,(S-\log p)_+\}.
\]
Then $Y_r=H+rB$ has CDF~\eqref{eq:cdf-probability-family}
for $0<r\le1$. For $r_2>r_1>0$, the ratio
$Y_{r_2}/Y_{r_1}$ is constant on $\log p<S\le\log q$
and strictly decreasing thereafter. After division by their
respective means, the two quantiles consequently cross from
above to below. They are distinct and have mean one, so
Lemma~\ref{lem:quantile-crossing} shows that $s/m$ decreases
strictly, or equivalently $m/s$ increases strictly.
This comparison holds for every $r>0$.

	The endpoint values of this strictly increasing ratio are
		\[
		\lim_{r\downarrow0}\frac m s
		=\frac{D(q)}{\sqrt{V(q)}},\qquad
		\left.\frac m s\right|_{r=1}
		=\frac{D(p)}{\sqrt{V(p)}}.
		\]
		The value at $r=0$ is only a limit: the laws converge weakly to
		the one-piece law with atom $q$ at zero, as the mass of the first
		interval joins the endpoint atom. Their supports lie in the fixed
		interval $[0,-\log p]$, so their moments converge as well.
	Consequently, $(p,q)\in\mathcal D_a$ holds precisely when there
	is a unique $r\in(0,1]$ such that $m=as$.

	Since $m,s>0$, squaring this condition is equivalent to
	\begin{equation}\label{eq:cdf-slope-quadratic}
		\alpha r^2+2\beta r-\gamma=0,
	\end{equation}
	with the coefficients in~\eqref{eq:cdf-probability-coefficients}.
	Here $\gamma>0$.
As $r$ passes through the admissible root, $m/s-a$ changes
from negative to positive. The same is true of
$m^2-a^2s^2$, since $m+as>0$. This quadratic therefore has
a simple root there, including when $r=1$, because the
monotonicity holds for all $r>0$. Hence
\[
 \alpha r+\beta=\sqrt{\beta^2+\alpha\gamma}>0,\qquad
 \beta+\sqrt{\beta^2+\alpha\gamma}=\frac\gamma r>0.
\]

		Thus $r$ is exactly the expression
		in~\eqref{eq:cdf-probability-root}, including its positivity claims.

	For $Z=(Y-m)/s$, the condition $m=as$ places the atom
		at $-a$, while the upper cutoff $Z=a$ corresponds to $Y=2m$.
		Its signed displacement from the junction is
		$2m-ru=2D(q)+r(u-2w)=z$.
	Formula~\eqref{eq:cdf-probability-family} therefore gives
	\begin{equation}\label{eq:cdf-upper-cutoff-value}
		F_{p,q,r}(2m)=\min\{1,qe^{\min\{z,z/r\}}\}.
	\end{equation}
	Since $2m>0$, this cutoff carries no atom. Hence
		\[
		\Pp(|Z|\ge a)=p+1-F_{p,q,r}(2m),
		\]
		which is the objective in~\eqref{eq:cdf-exact-two-parameter}.
		Denote its supremum over $\mathcal D_a$ by $\mathcal S(a)$.
		Every law with CDF~\eqref{eq:cdf-probability-family} has a log-concave CDF, so
		$\mathcal S(a)\le\Gamma(a,a)$.

	Conversely, every one- or two-piece standardized law
		with its atom at $-a$ has the form~\eqref{eq:cdf-probability-family}
		after translating its endpoint to zero and rescaling its final
		logarithmic slope to one. The one-piece case is represented by
		$r=1$ and any interior split $p<q<1$.
		Thus all attaining laws of this type are included in $\mathcal S(a)$.
		An attaining law with inactive lower tail has probability at most
		$R(a)$. Proposition~\ref{prop:cdf-endpoint} therefore gives
		\begin{equation}\label{eq:cdf-probability-comparison}
			\mathcal S(a)\le\Gamma(a,a)
			\le\max\{\mathcal S(a),R(a)\}.
		\end{equation}
		It remains to show $R(a)\le\mathcal S(a)$.

	Take the upper-tail optimizer $\widehat Z_{t_a}$, with
		$t_a=A^{-1}(a)$, from Theorem~\ref{thm:cdf-one-sided}.
		If its lower tail is active, Lemma~\ref{lem:cdf-one-piece}
		compares it with a one-piece law whose atom is at $-a$; consequently,
		\[
		R(a)\le\Pp(|\widehat Z_{t_a}|\ge a)\le\mathcal S(a).
		\]
		Otherwise put $q=t_a$. Its inactive lower tail means
		$D(q)/\sqrt{V(q)}<a$. Fix this $q$ and let $p\downarrow0$.
		For sufficiently small $p$, $(p,q)\in\mathcal D_a$.
		Since $u\to\infty$, $w\to q$, $\alpha/u^2\to1$, and
		$\beta/u\to D(q)$, formula~\eqref{eq:cdf-probability-root} gives
		\begin{equation}\label{eq:cdf-boundary-ratio-limit}
			ru\longrightarrow
			\frac{\gamma}{D(q)+\sqrt{D(q)^2+\gamma}}
			=a\sqrt{V(q)}-D(q)>0,
			\qquad r\longrightarrow0.
		\end{equation}
		It follows that $z\to D(q)+a\sqrt{V(q)}>0$, so
		$\min\{z,z/r\}=z$ for small $p$. The objective therefore tends to
		\[
		\left[1-qe^{D(q)+a\sqrt{V(q)}}\right]_+
		=R(a),
		\]
		where the equality follows from $q=t_a$ and
		\eqref{eq:cdf-right-profile}. Thus $R(a)\le\mathcal S(a)$
		in this case as well.

		Combining this with~\eqref{eq:cdf-probability-comparison} gives
		$\mathcal S(a)=\Gamma(a,a)$ and proves sharpness.
		Attainment in the original distribution class follows from
		Theorem~\ref{thm:cdf-two-sided}; the use of a supremum accommodates
		the possible boundary limit $p\downarrow0$.
\end{proof}

\begin{corollary}[Two-parameter reduction for unequal deviations]
\label{cor:cdf-unequal-two-parameter}
For $a,b>0$, use $\mathcal D_a$ and $u,w,r$ from
Theorem~\ref{thm:cdf-two-parameter}, and define
\begin{equation}\label{eq:cdf-final-piece-objective}
 \begin{aligned}
 m&=D(q)+r(u-w),\qquad z_{a,b}=(1+b/a)m-ru,\\
 \mathcal J_{a,b}(p,q)&=p+\left[1-qe^{z_{a,b}}\right]_+.
 \end{aligned}
\end{equation}
Then
\begin{equation}\label{eq:cdf-unequal-two-parameter}
 \Gamma(a,b)=\max\left\{
 \sup_{0\le t<1}\{F_t(-a)+1-F_t(b)\},\quad
 \sup_{(p,q)\in\mathcal D_a}\mathcal J_{a,b}(p,q)
 \right\},
\end{equation}
where $F_t$ is given by~\eqref{eq:cdf-extremizer-cdf} and
$F_0$ is the CDF of $1-E$.
If $b\ge a$ or $ab\ge1$, the separate one-piece maximization
can be omitted:
\begin{equation}\label{eq:cdf-unequal-endpoint-only}
 \Gamma(a,b)=\sup_{(p,q)\in\mathcal D_a}\mathcal J_{a,b}(p,q).
\end{equation}
In particular, for equal deviations the supremum in
\eqref{eq:cdf-exact-two-parameter} is unchanged if
$\min\{z,z/r\}$ is replaced by $z$.
\end{corollary}
\begin{proof}
\emph{The final exponential piece.}
For the standardization of a law with CDF~\eqref{eq:cdf-probability-family}
and $m=as$, the endpoint atom is at $-a$ and its actual tail is
$p+[1-qe^{\min\{z_{a,b},z_{a,b}/r\}}]_+$, so
$\mathcal J_{a,b}$ is a lower bound for that probability.
Equality holds if $r=1$ or $z_{a,b}\ge0$.
The proof of Theorem~\ref{thm:cdf-two-sided} supplies a maximizer
with one piece, or with two genuine pieces and both tails active.
In the latter case its atom is at $-a$ and its upper cutoff
is on the final piece, so $z_{a,b}\ge0$.
Thus the two suprema in~\eqref{eq:cdf-unequal-two-parameter}
recover a maximizer, while neither exceeds $\Gamma(a,b)$.

\emph{One-piece laws with active lower tail.}
If $b\ge a$ or $ab\ge1$, Lemma~\ref{lem:cdf-one-piece} bounds
all these laws by the member with $t=L(a)$.
It is represented in the endpoint family by $p=L(a)$, $r=1$,
and any $q\in(p,1)$, so its tail is included in the endpoint supremum.

\emph{One-piece laws with inactive lower tail.}
Fix their parameter $q>L(a)$ and let $p\downarrow0$.
The explicit root~\eqref{eq:cdf-probability-root} gives
the limit~\eqref{eq:cdf-boundary-ratio-limit} for this fixed $q$.
Using~\eqref{eq:cdf-probability-moments}, it follows that
\[
 m\longrightarrow a\sqrt{V(q)},\qquad
 z_{a,b}\longrightarrow D(q)+b\sqrt{V(q)}>0.
\]
Consequently $\mathcal J_{a,b}(p,q)\to1-F_q(b)$,
by~\eqref{eq:cdf-extremizer-cdf}.
Under either stated condition, every one-piece contribution
is therefore at most the endpoint supremum. This proves
\eqref{eq:cdf-unequal-endpoint-only} and its equal-deviation consequence.
\end{proof}

\section{Numerical evaluation and comparisons}\label{sec:evaluation}

Section~\ref{sec:statements} illustrated the density bounds numerically.
Here we discuss how to evaluate the formulas and compare the distribution
classes. In particular, the CDF plots distinguish the lower tail from
the upper tail.

\subsection{Numerical evaluation}

For the truncated-exponential density $h_\theta$
	in~\eqref{eq:truncated-exponential}, use the parameter
	\begin{equation}\label{eq:phi-density-ratio}
		t=\frac{h_\theta(1-)}{h_\theta(0+)}-1=e^\theta-1.
	\end{equation}
	Thus $1+t$ is the ratio of the endpoint density limits.
	In this parametrization, the objective defining the one-sided bound
	$\phi$ no longer contains separate mean and variance functions.

\begin{proposition}[Alternative one-parameter expression]
	\label{prop:alternative-phi}
	For $t\in(-1,\infty)\setminus\{0\}$ and $a\ge0$, define

		\begin{equation}\label{eq:alternative-phi-integrand}
			f(t;a)=\left[
			\frac{1+t}{t}\left\{1-\exp\left(
			\frac{\log(1+t)+a\sqrt{t^2-(1+t)\log^2(1+t)}}{t}-1
			\right)\right\}\right]_+.
		\end{equation}
		The radicand is strictly positive on this domain.
	The continuous extensions are
	\begin{equation}\label{eq:alternative-phi-limits}
		\begin{aligned}
			f(0;a)&=\frac12(1-a/\sqrt3)_+,\\
			f(-1;a)&=e^{-a-1},\\
			f(\infty;a)&=(1-e^{a-1})_+.
		\end{aligned}
	\end{equation}
	Then
	\begin{equation}\label{eq:alternative-phi}
		\phi(a)=\sup_{-1<t<\infty}f(t;a)
		=\max_{t\in[-1,\infty]}f(t;a).
	\end{equation}
	Here $[-1,\infty]$ is the interval in the extended real
		line, including $t=-1$ and $t=\infty$. These endpoints correspond
		to the standardized laws $E-1$ and $1-E$, respectively,
		where $E\sim\Exp(1)$.
\end{proposition}

\begin{proof}
Put $\theta=\log(1+t)$. Equation~\eqref{eq:one-moments} gives
\[
 \theta(m_\theta-1)=\frac{\theta}{t}-1,\qquad
 \theta s_\theta=\frac{\sqrt{t^2-(1+t)\theta^2}}{t},\qquad
 t^2-(1+t)\theta^2=t^2\theta^2s_\theta^2>0.
\]
Substitution in~\eqref{eq:one-tail} yields $f(t;a)=T(\log(1+t),a)$.
Since $m_\theta+a s_\theta>0$, only exit through the upper endpoint
is possible. The positive part therefore applies to the whole product,
including when $(1+t)/t<0$.
The limiting values and the maximum follow from the family limits
and continuity already established in Section~\ref{sec:statements}.
\end{proof}

For the density families
	in~\eqref{eq:truncated-exponential} and~\eqref{eq:symmetric-density},
	the closed moment formulas suffer from cancellation near their
	uniform limits $\theta=0$ and $q=0$. Their moments can instead
	be computed by numerical integration of the densities or by
	Taylor expansions. The same care is needed near $t=0$
	in~\eqref{eq:alternative-phi-integrand}, since
	\[
	t^2-(1+t)\log^2(1+t)=\frac{t^4}{12}+O(t^5).
	\]

Appendix~\ref{app:reproducibility} gives the reproduction instructions.
The floating-point evaluations illustrate the sharp formulas; their
role is distinguished from the interval proof certificate in
Section~\ref{sec:certificate}.

\subsection{One-sided and two-sided comparisons}

For log-concave densities, the sharp one-sided and two-sided bounds are $\phi$ and
$\Theta=\max\{\phi,\Psi\}$; for symmetric log-concave
densities, they are $\Psi/2$ and $\Psi$, respectively.
For log-concave CDFs, Theorem~\ref{thm:cdf-one-sided} gives the distinct
lower- and upper-tail bounds $L$ and $R$, and
Theorem~\ref{thm:cdf-two-parameter} gives the two-sided bound
$\Gamma(a,a)$. Reflection exchanges the CDF and survival-function
conditions, so $L$ is also the sharp upper-tail bound for log-concave
survival functions. For absolutely continuous distributions,
log-concavity of the survival function is equivalent to the existence
of a density $f$ with nondecreasing hazard rate $f(x)/(1-F(x))$
on $\{F<1\}$, the increasing-failure-rate
(IFR) condition~\cite[Section~3.2]{bagnoli2005}.

The normal location-scale family has exact one-sided and two-sided
probabilities $\Phi_{\rm N}(-a)$ and $2\Phi_{\rm N}(-a)$, where
$\Phi_{\rm N}$ is the standard normal CDF.
The comparisons below concern $a>0$; values shown at
$a=0$ are right limits as $a\downarrow0$. For classes permitting atoms,
these limits need not bound $\Pp(Z\ge0)$ for a standardized r.v.~$Z$.
For example, the symmetric one-sided bound tends to $1/2$, whereas
a symmetric law with an atom at zero has $\Pp(Z\ge0)>1/2$.

\begin{figure}[!htbp]
 \centering
 \includegraphics[scale=0.8]{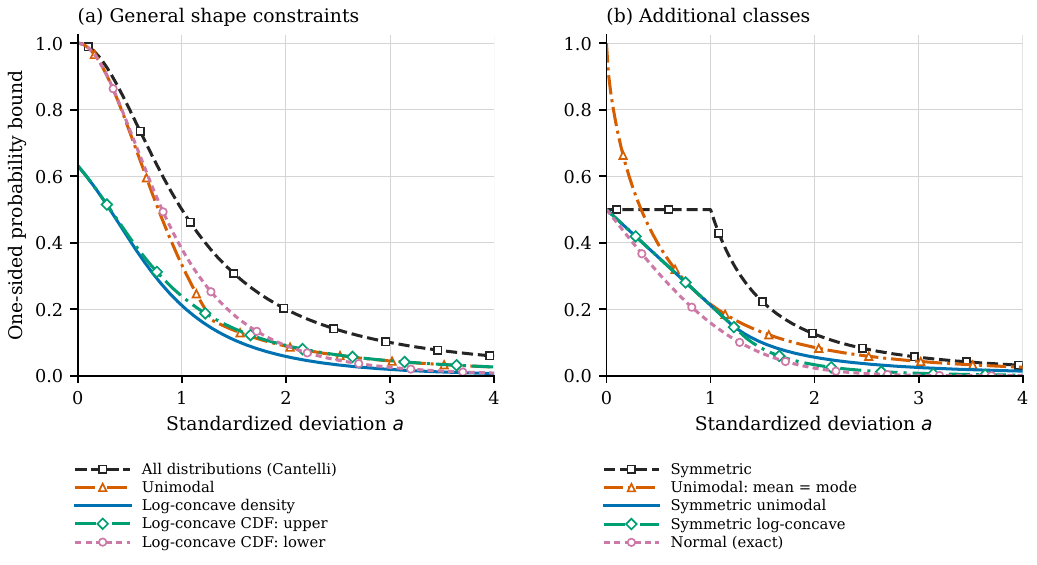}
 \caption{Numerical comparison of sharp one-sided bounds for $0<a\le4$. The CDF curves have distinct tail orientations. Panel (b) compares additional classes with established sharp bounds. Values at zero are right limits. Dash patterns and markers distinguish the curves in monochrome.}\label{fig:comparison-one-full}
\end{figure}

\begin{figure}[!htbp]
 \centering
 \includegraphics[scale=0.8]{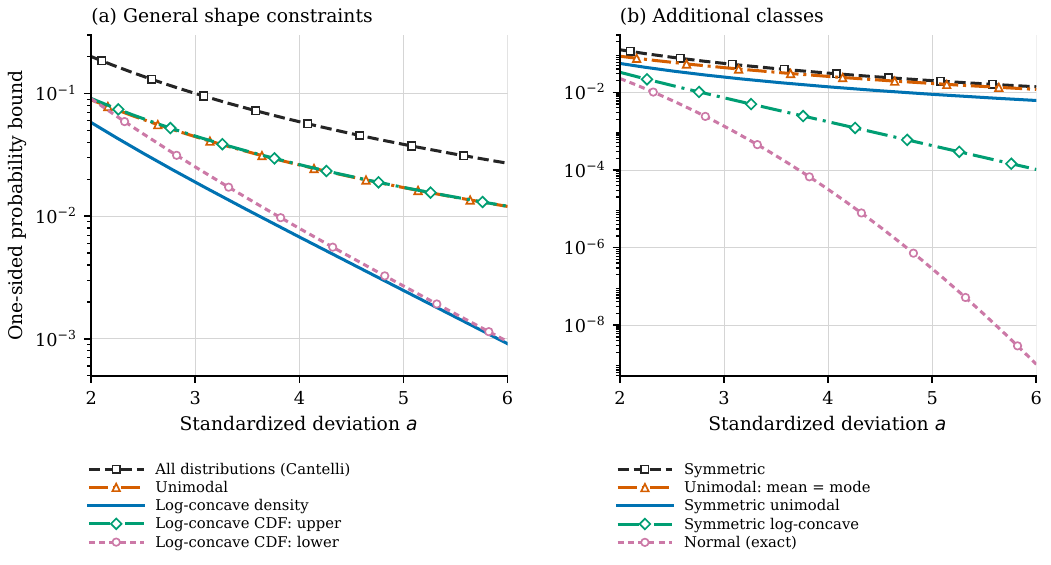}
 \caption{The same sharp one-sided bounds for $2\le a\le6$. The probability axes are logarithmic and use different vertical ranges. The CDF lower-tail curve is also the sharp upper-tail bound for log-concave survival functions. Styles agree with Figure~\ref{fig:comparison-one-full}.}\label{fig:comparison-one-tail}
\end{figure}

Figures~\ref{fig:comparison-one-full} and~\ref{fig:comparison-one-tail}
compare the one-sided bounds with Cantelli's bound
in~\eqref{eq:classical} and the unimodal bound $U$
in~\eqref{eq:unimodal-one-comparison}. The curve labelled
``Log-concave CDF: lower'' concerns $X\le\mu-a\sigma$;
every other one-sided curve concerns $X\ge\mu+a\sigma$.

The class of log-concave densities is closed under
reflection and is contained in both the log-concave CDF and
log-concave survival-function classes. Also, $E-1$, with
$E\sim\Exp(1)$, has a log-concave density and upper-tail probability
$e^{-a-1}$. Consequently,
\begin{equation}\label{eq:comparison-inclusions}
 e^{-a-1}\le\phi(a)\le\min\{L(a),R(a)\},\qquad
 \Theta(a)\le\Gamma(a,a),\qquad a>0.
\end{equation}
The CDF profiles have different tail scales.

\begin{proposition}\label{prop:cdf-asymptotics}
	For $a>0$,
	\begin{equation}\label{eq:cdf-upper-simple}
		R(a)<\frac{4}{9a^2}.
	\end{equation}
	As $a\to\infty$,
	\begin{equation}\label{eq:cdf-asymptotics}
		L(a)\sim e^{-a-1},\qquad R(a)\sim\frac{4}{9a^2}.
	\end{equation}
	For $X$ as in Theorem~\ref{thm:cdf-one-sided},
		\eqref{eq:cdf-upper-simple} gives, in the original units,
		\[
		\Pp(X-\mu\ge r)<\frac{4\sigma^2}{9r^2},
		\qquad r>0.
		\]
\end{proposition}

\begin{proof}
Fix $a>0$, take $t=t_a=A^{-1}(a)$, and put $x=1-t$.
By~\eqref{eq:cdf-central-moment-comparison},
$z:=x-a\sqrt{V(t)}=-s_t>0$ and $R(a)=1-e^{-z}$.
Moreover,
\[
 D(1-x)=-\log(1-x)-x\ge\frac{x^2}{2},\qquad
 V(1-x)=2\int_0^x D(1-y)\,dy\ge\frac{x^3}{3}.
\]
Therefore
\[
 R(a)<z\le x-\frac a{\sqrt3}x^{3/2}
 \le\max_{y\ge0}\left(y-\frac a{\sqrt3}y^{3/2}\right)
 =\frac4{9a^2},
\]
proving~\eqref{eq:cdf-upper-simple}.

As $a\to\infty$, $t_a\uparrow1$. With $x=1-t_a$, Taylor expansion gives
$D(1-x)\sim x^2/2$ and $V(1-x)\sim x^3/3$, hence
$a^2=V/D^2\sim4/(3x)$ and
$R(a)=1-\exp\{V/D-x\}\sim x/3$.
Thus $R(a)\sim4/(9a^2)$.
For the lower tail, put $t=L(a)$ and $u=-\log t\to\infty$.
Then $a=D(t)/\sqrt{V(t)}=u-1+O(u^2e^{-u})$, so
$L(a)=e^{-u}\sim e^{-a-1}$.
\end{proof}

Combining~\eqref{eq:comparison-inclusions} with
Proposition~\ref{prop:cdf-asymptotics} gives
\begin{equation}\label{eq:comparison-tail-scales}
 \phi(a)\sim L(a)\sim e^{-a-1},\qquad
 R(a)\sim U(a)\sim\frac4{9a^2},\qquad a\to\infty.
\end{equation}
Thus the density bound and the CDF lower-tail bound are
asymptotically equal, while the CDF upper-tail bound has the
same polynomial decay as the unimodal one-sided bound.

\begin{figure}[!htbp]
 \centering
 \includegraphics[scale=0.8]{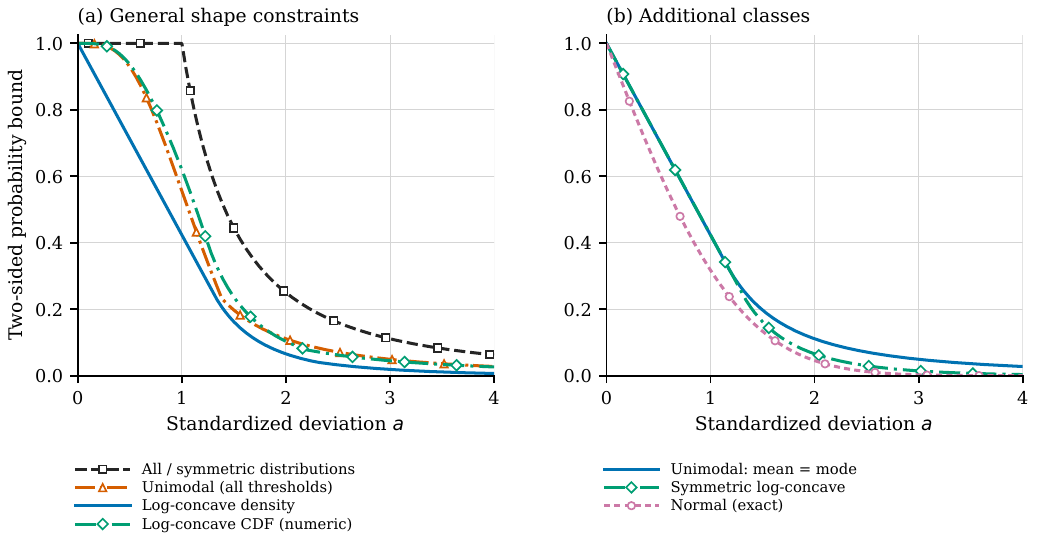}
 \caption{Numerical comparison of sharp two-sided bounds. The arbitrary-mode unimodal curve uses the complete sharp bound in Theorem~\ref{thm:unimodal-all}. The CDF curve numerically evaluates Theorem~\ref{thm:cdf-two-parameter}. The ``mean = mode'' curve also represents the sharp symmetric-unimodal bound. The normal curve gives its exact tail probability.}\label{fig:comparison-two-full}
\end{figure}

\begin{figure}[!htbp]
 \centering
 \includegraphics[scale=0.8]{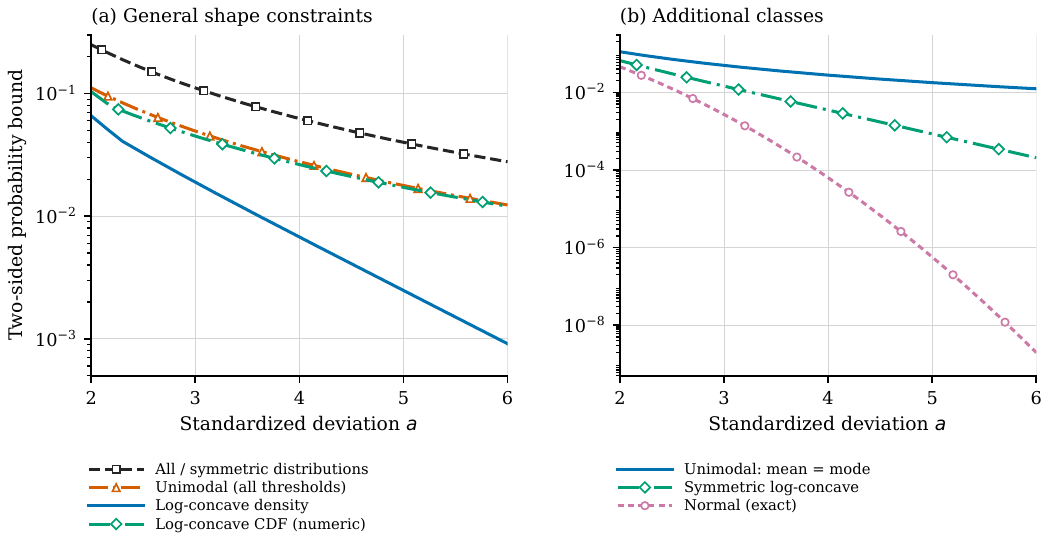}
 \caption{The same sharp two-sided bounds for $2\le a\le6$, on logarithmic probability axes with different vertical ranges. The Gauss and arbitrary-mode unimodal bounds both equal $4/(9a^2)$ here; they appear in separate panels for legibility.}\label{fig:comparison-two-tail}
\end{figure}

Figures~\ref{fig:comparison-two-full} and~\ref{fig:comparison-two-tail} compare the two-sided bounds. The arbitrary-mode unimodal curve uses Theorem~\ref{thm:unimodal-all} for all $a>0$. A single curve represents both the mean-equals-mode and symmetric-unimodal classes, whose two-sided bound is $G$; symmetry alone also leaves the classical two-sided Chebyshev bound unchanged.

For densities and CDFs, the plotted curves are numerical evaluations of the proved sharp formulas. The plotted values are approximations, not certified upper bounds for the maxima.
The CDF computation includes the one-piece boundary
and the upper-tail contribution $R(a)$ in
\eqref{eq:cdf-boundary-decomposition}, and searches the two-variable
domain in~\eqref{eq:cdf-probability-domain} without assuming a
classification of its optimizers.

\FloatBarrier

\appendix
\section{The sharp two-sided unimodal bound}\label{app:unimodal-proof}

This appendix proves Theorem~\ref{thm:unimodal-all}, whose formula
was stated by Bottomley~\cite[April 2002]{bottomley2002}.
A quadratic majorant of the tail probability on each uniform
component gives both branches directly, without an extremizer
reduction or a stationarity argument.

\begin{proof}[Proof of Theorem~\ref{thm:unimodal-all}]
\emph{Uniform components and their moments.}
Put $Z=(X-\mu)/(a\sigma)$, so $\E Z=0$ and
$v:=\E Z^2=a^{-2}$, with cutoffs $-1,1$.
Reflect to make a mode $m_0$ nonnegative. If $m_0\le1$, set
$Y=Z$, $m=m_0$; otherwise set $Y=\min\{Z,1\}$, $m=1$.
Clipping preserves the closed tail event and gives a unimodal
law with mode one, since the CDF below one is convex.

Khintchine's representation~\cite{khintchine1938}\cite[Lemma~A.1]{ion2023} writes
$Y=m+UW$, with $U$ uniform on $(0,1)$ and independent of $W$.
Thus $Y$ is a mixture of uniform intervals with endpoint $m$;
$W=0$ represents a modal atom. Its moment identities give
\begin{equation}\label{eq:unimodal-component-moments}
 \E W\le-2m,\qquad \E W^2\le3(v+m^2).
\end{equation}
There is equality without clipping. With clipping, use
$\E Y\le0$ and $(Y-1)^2\le(Z-1)^2$ in
$\E W=2(\E Y-m)$ and $\E W^2=3\E(Y-m)^2$.

\emph{A quadratic majorant.}
Parameterize $m=t(3-t^2)/2$, $0\le t\le1$, and define
$g_m(w)=\Pp(|m+Uw|\ge1)$.
For $0<u\le8/\{3(4-t^2)\}$, the nonnegative quadratic
\begin{equation}\label{eq:unimodal-quadratic-majorant}
 P_{t,u}(w)=1-\frac38(4-t^2)u
                  +\frac u2(uw+3t/2)^2
\end{equation}
majorizes $g_m(w)$. Indeed, for $w>0$,
$g_m(w)=[1-(1-m)/w]_+$. With $x=uw$, the difference
between $P_{t,u}(w)$ and $1-(1-m)/w$, multiplied by $2x/u$, is
\[
 (x+t)^3-3(x+t)+2=(x+t-1)^2(x+t+2)\ge0.
\]
For $w<0$, replace $w$ by $|w|$ and $t$ by $-t$.
At $w=0$ the claim also holds, including the modal atom at
$m=t=1$, where $P_{1,u}(0)=1$.
Taking expectations and using~\eqref{eq:unimodal-component-moments}
therefore yields
\begin{equation}\label{eq:unimodal-majorant-bound}
 \Pp(|Z|\ge1)
 \le1-\frac32u\{1-vu^2-(t-um)^2\}.
\end{equation}

\emph{Choosing the scale.}
Put $z=ut^2$. The allowed region is
$0<u$, $0\le z\le u$ and $u-z/4\le2/3$, and the bound
in~\eqref{eq:unimodal-majorant-bound} becomes
\begin{equation}\label{eq:unimodal-scale-bound}
 B(u,z)=1-\tfrac32u+\tfrac32vu^3
                +\tfrac32z(1-3u/2+z/2)^2.
\end{equation}
Set $u_*:=\min\{8/9,4/[3(1+v)]\}$.
For each $t$, choose the largest admissible $u\le u_*$
on the ray $z=ut^2$. These choices lie on $u=u_*$ or
$u=2/3+z/4$. On the first segment, $B$ increases with $z$
because $1-3u/2+z/2\ge z/8\ge0$.
On the second, its last term is $3z^3/128$, so $B$ is convex
in $z$ and its maximum occurs at an endpoint.
The joining point lies on the first segment and is therefore
already bounded by $B(u_*,u_*)$.

If $u_*\ge2/3$, equivalently $v\le1$, the other endpoint
is $(u,z)=(2/3,0)$ and contributes $4v/9$.
If $u_*<2/3$, only the first segment is present.
At $t=1$ the bound is
\[
 B(u_*,u_*)=1-3u_*^2+\tfrac32(1+v)u_*^3.
\]
This equals $C(v):=1-16/[9(1+v)^2]$ for $v\ge1/2$,
and $(256v-77)/243\le4v/9$ for $v\le1/2$.
Thus the bounds in the three ranges $v\le1/2$,
$1/2\le v\le1$, and $v\ge1$ are, respectively,
$4v/9$, $\max\{4v/9,C(v)\}$, and $C(v)$.

For $w=a^2\in[1,2]$, direct subtraction gives
\[
 C(1/w)-\frac4{9w}
 =-\frac{7w^3-14w^2-w+4}{9w(1+w)^2}.
\]
The cubic is negative at $1$ and $4/3$, positive at $2$,
and has only one positive critical point. Thus its unique zero
in $[1,2]$ is its largest positive zero, $a_*^2\in(4/3,2)$.
This gives exactly the two branches in the theorem.

\emph{Attainment.}
For the first branch, set $d=3(1+v)/2\ge2$, put mass
$1-2/d$ at one, and distribute the remaining mass $2/d$
uniformly on $[1-d,1]$.
The mixture has mean zero, second moment $-1+2d/3=v$,
and central probability $4/d^2=1-C(v)$.
For the second branch, put mass $4v/3$ uniformly on
$[-3/2,3/2]$ and the rest at zero. This is a probability law
because $a_*^2>4/3$, and its variance and tail probability
are $v$ and $4v/9$. Multiplying these variables by $a$
gives the standardized attaining laws stated in the theorem.

The constants remain sharp as suprema when only densities
are allowed. Replace each modal atom by a uniform law on a
shrinking interval about the mode and normalize the moments.
When the atom lies at a threshold, first use the extremizer
for $a+\varepsilon$ and choose the smoothing interval small
enough to keep that mass outside the threshold $a$ after
normalization. Letting $\varepsilon\downarrow0$ proves the claim.
\end{proof}

\section{Auxiliary analytical proofs}\label{app:analytic}

We prove Theorem~\ref{thm:side-inverse} and Proposition~\ref{prop:short-piece} from Section~\ref{sec:reduction}, followed by Theorem~\ref{thm:steep} from Section~\ref{sec:steep}. We retain the notation of those sections.

\subsection{Determining the rate and cutoff of one exponential piece}\label{app:side-inverse}

\begin{proof}[Proof of Theorem~\ref{thm:side-inverse}]
Fix $p$ and $\kappa>1/\{p(1-p)\}$. For integers $j\ge0$, write
\begin{equation}\label{eq:side-residuals}
 I_j(b,t)=E_j(b,t)-\kappa B_j(p,b).
\end{equation}
The concave quadratic $\kappa w_p$ starts above one and ends at
zero, so it crosses one exactly once in $(0,p)$, at a point $\xi$.
The function
\[
 e^{b\xi}I_0(b,p)
 =\int_0^p\{1-\kappa w_p(z)\}e^{-b(z-\xi)}\,dz
\]
is strictly decreasing in $b$: its derivative has integrand
$-(z-\xi)\{1-\kappa w_p(z)\}e^{-b(z-\xi)}<0$ except at $\xi$.
Its limits at $b=-\infty,+\infty$ are $+\infty,-\infty$,
respectively. Let $b_0$ be its unique zero.

\emph{A minimum of the mass-matching cutoff.}
Since $\partial_t I_0=e^{-bt}>0$, the equation $I_0(b,t)=0$
defines a unique smooth cutoff $t=t(b)\in(\xi,p)$ exactly when
$b<b_0$. At both ends of this interval $t(b)\to p$.
At $b_0$ this follows by continuity. At $-\infty$, fix $z_0<p$:
the integral of $w_p(z)e^{-bz}$ over any fixed subinterval of
$(z_0,p)$ eventually exceeds the entire integral of $e^{-bz}$
over $(0,z_0)$, forcing $t(b)>z_0$.

Along this curve,
\begin{equation}\label{eq:side-cutoff-derivative}
 e^{-bt}t'(b)=I_1(b,t).
\end{equation}
At a stationary cutoff the signed integrand
$\{\ind_{(0,t)}-\kappa w_p\}e^{-bz}$ has sign pattern $-,+,-$,
with changes at $\xi,t$. Multiplication by $(z-\xi)(z-t)$
and the two zero moments therefore give $I_2(b,t)<0$.
Differentiating~\eqref{eq:side-cutoff-derivative} at that point
yields $e^{-bt}t''(b)=-I_2(b,t)>0$.
The cutoff has an interior minimum because its two endpoint
limits are $p$. Every stationary point is a strict minimum,
so it has exactly one: two minima would enclose a stationary
maximum. This proves existence and uniqueness in~\eqref{eq:side-two}.

\emph{Smoothness and all four derivatives.}
The two matching equations give a common mean $\nu(p,b)$, so
$\Delta=-I_2/(\kappa B_0)>0$ and $S=-I_2>0$.
Measure distance from the outer endpoint by $u=p-z$ and
write $c=p-t$. In this coordinate the weight is $u(1-u)$,
independent of $p$. Introduce, for integers $j\ge0$,
\[
 M_j=\int_0^p u^{j+1}(1-u)e^{bu}\,du,\qquad
 \mathcal R_j=\int_c^p u^je^{bu}\,du-\kappa M_j.
\]
Changing variables in~\eqref{eq:side-two} gives
$\mathcal R_0=\mathcal R_1=0$ and
\[
 M_0=e^{bp}B_0,\qquad M_1=(p-\nu)M_0,
 \qquad \mathcal R_2=-e^{bp}S.
\]
Here $B_j$ and $\nu$ are evaluated at $(p,b)$.
Differentiating the two zero residuals yields
\begin{equation}\label{eq:side-total-differential}
 0=\mathcal R_{j+1}\,db-c^je^{bc}\,dc
       -p^j\omega e^{bp}\,dp-M_j\,d\kappa,
 \qquad j=0,1.
\end{equation}
Since $\mathcal R_1=0$ and $\mathcal R_2<0$, the Jacobian in
$(c,b)$ is triangular and nonsingular; the implicit function
theorem proves smoothness. The $j=0$ equation and the difference
of the $j=1$ equation and $c$ times the $j=0$ equation give
\[
 \eta\,dc=-\omega\,dp-B_0\,d\kappa,\qquad
 S\,db=-\omega t\,dp-B_0(t-\nu)\,d\kappa.
\]
Using $dt=dp-dc$ proves~\eqref{eq:side-derivatives}; their strict
signs also use $0<\nu<t$.
The same existence and differentiation arguments apply at
$\kappa=1/\{p(1-p)\}$ when $p>1/2$: then $\kappa w_p(0)=1$
and $\kappa w_p>1$ immediately to its right, with a unique
interior crossing $\xi$. The inverse is consequently smooth
up to this boundary.

For $p\le1/2$, the equality level $\kappa=1/\{p(1-p)\}$
has no finite solution: its signed residual has just one sign
change and cannot have both zero mass and zero first moment.
If the rate had a finite limit at this level, continuity of the
mass equation would give a cutoff strictly between zero and $p$,
and hence such a solution. Monotonicity therefore forces the
divergence in~\eqref{eq:reconstruction-boundary-limit}.
\end{proof}

\subsection{Exclusion of a short support piece}\label{app:short-piece}

\begin{proof}[Proof of Proposition~\ref{prop:short-piece}]
Put $r=1-p$ and $d=r-t_R>0$. In the coordinate $u=r-z$,
the two right-side matching equations~\eqref{eq:side-two} give
\[
 \kappa\int_0^r u^2(1-u)e^{qu}\,du
 =\int_d^r ue^{qu}\,du<\int_0^r ue^{qu}\,du.
\]
Since $1/\kappa<pr$ and
$u(1-u)-pr=(u-p)(r-u)$, the auxiliary r.v. $U$ with density
proportional to $u(r-u)e^{qu}$ on $(0,r)$ satisfies $M:=\E U<p$.
Integrating the derivative of $u^2(r-u)^2e^{qu}$ gives
\[
 2r-4M+q\E[U(r-U)]=0.
\]
Here $\E[U(r-U)]=M(r-M)-\Var(U)<M(r-M)$, and
$r\ge3p>3M$. Consequently
\begin{equation}\label{eq:short-piece-rate}
 -q=\frac{2(r-2M)}{\E[U(r-U)]}
 >\frac{2(r-2M)}{M(r-M)}>\frac1M>\frac1p.
\end{equation}

Put $h=-q$. Genuine concavity gives $b>h$.
If $E$ is exponential with rate $h$, the ratio of the density of $Y$ to that
of $r-E$ is zero below $-p$, proportional to $e^{(b-h)y}$
on $(-p,0)$, and equal to the same proportionality constant on $(0,r)$.
It is nondecreasing, so the covariance inequality gives
$m\ge\E(r-E)=r-1/h>r-p$.
Using $t_R<r$ and $t_L>0$ now yields
\[
 \mathcal F=m-\frac{t_R-t_L}{2}>\frac r2-p\ge\frac18.
\]
\end{proof}

\subsection{Exclusion of steep slopes}\label{app:steep}

\begin{proof}[Proof of Theorem~\ref{thm:steep}]
By Lemma~\ref{lem:monotone}, $b>q\ge60$ and
$m>\delta=(r-p)/2$. Extend the two exponential pieces to
$\R$ and normalize, obtaining a density $g$ with mean
$d=1/q-1/b$; conditioning it on $(-p,r)$ gives $Y$.
We first show $m<d$.
Pair $g(\delta\pm z)$, $z>0$. Their right-to-left ratio $R(z)$
has logarithm $-2qz$ for $z\le\delta$ and
$(b-q)z-(b+q)\delta$ thereafter.
The pair mean is $\psi(z)=\delta+z\{R(z)-1\}/\{R(z)+1\}$.
It is at most $\delta$ until $R$ exceeds one and strictly
increases afterwards. Since the density-weighted average of
$\psi$ over $z<1/2$ is
$m>\delta$, $\psi(1/2)>m$ and every pair beyond $1/2$
has mean greater than $m$. Thus $d>m$.

At fixed $\kappa$, let $\ell$ run from $p$ to $r$ and put
$x=1/b(\ell,\kappa)$, $t=t(\ell,\kappa)$,
$\tau=t/x$, $\eta=e^{-\tau}$, and
$\omega_\ell=\kappa\ell(1-\ell)-1>0$.
Since $\ell(1-\ell)\ge pr$, the inverse is defined throughout, and
$0<x\le1/q$. The mean comparison above gives $\delta<m<d<1/q$, hence $|2\ell-1|\le2\delta<2/q$.
We show that $t-2x$ increases along this path.
Write $S=\kappa B_2(\ell,1/x)-E_2(1/x,t)$ and
$L=\ell/x>15$. For $P(u)=u^2-6u+6$, elementary integration gives
\[
 \int_0^\infty P(u)e^{-u}\,du=2,\quad
 \int_0^\infty uP(u)e^{-u}\,du
 =\int_0^\infty u^2P(u)e^{-u}\,du=0.
\]
The weight $w_\ell(xu)$ is negative past $L$, where $P$ is
positive. Extending its mass integral and its integral against
$P$ to infinity therefore lowers both. The matching equations
allow $u^2$ to be replaced by $P$ in the second-moment residual,
so
\begin{equation}\label{eq:steep-side-bounds}
 \begin{aligned}
 \eta&\le-\omega_\ell+\kappa(1-2\ell)x+2\kappa x^2
       <4\kappa/q^2<e^{-4},\\
 S/x^3&\ge2\omega_\ell+\eta(\tau^2-4\tau+2).
 \end{aligned}
\end{equation}
Here $\int_\tau^\infty Pe^{-u}\,du
=\eta(\tau^2-4\tau+2)$, and
$4\kappa/q^2<1/81<e^{-4}$ follows from~\eqref{eq:rectangle} and $e<3$.
Thus $\tau>4$ and
$\tau^2-4\tau+2\ge(\tau-2)^2/2$.
With $h=\omega_\ell/\eta>0$, the derivatives
in~\eqref{eq:side-derivatives} give
\[
 \frac{dt}{dx}
 =\frac{(1+h)S}{\omega_\ell\tau x^3}
 \ge\frac{(1+h)\{(\tau-2)^2/2+2h\}}{h\tau}
 \ge\frac\tau2>2.
\]
The comparison with $\tau/2$ is equivalent to
$(2h-\tau+2)^2\ge0$.
Since $x$ strictly increases with $\ell$, integration yields
$t_R-t_L>2(1/q-1/b)=2d>2m$, contradicting~\eqref{eq:two-scalar}.
\end{proof}

\section{Interval verification and reproducibility}\label{app:interval}
\label{app:reproducibility}

\subsection{Enclosures on the parameter rectangle}\label{app:certificate-proof}

\begin{proof}[Proof of Proposition~\ref{prop:certificate}]
An interval enclosure contains every value under consideration
on a parameter box. Subscripts $-$ and $+$ denote its lower
and upper bounds. All computed bounds are rounded outwards.
We use the moments in~\eqref{eq:certificate-moments} and the
side quantities in~\eqref{eq:side-auxiliary-quantities};
write $S_L,S_R$ for the latter on the left and right.

\emph{Rates and cutoffs, including the singular boundary.}
For $p\in[p_-,p_+]\subset[1/4,1/2]$ and
$\omega\in[\omega_-,\omega_+]$, monotonicity of $p(1-p)$ gives
\begin{equation}\label{eq:certificate-kappa-bounds}
 \kappa_-:=\frac{1+\omega_-}{p_+(1-p_+)}\le\kappa
 \le\kappa_+:=\frac{1+\omega_+}{p_-(1-p_-)}.
\end{equation}
In the coordinates $(p,\omega)$, denote the right-side functions
by $q(p,\omega)$ and $t_R(p,\omega)$.
Lemma~\ref{lem:right} gives the corner bounds
\begin{equation}\label{eq:certificate-right-bounds}
 \begin{aligned}
 q_-&=q(p_-,\omega_+),&q_+&=q(p_+,\omega_-),\\
 t_{R,-}&=t_R(p_+,\omega_-),&t_{R,+}&=t_R(p_-,\omega_+),
 \end{aligned}
\end{equation}
widened by the verified inversions described below.
If $q_-\ge60$, the steep-slope test succeeds immediately.
The singular corner $(1/2,0)$ is never inverted: a box with
that upper corner is subdivided unless this test has succeeded.

For the left side, separate monotonicity in length and $\kappa$
gives $b_-=b(p_+,\kappa_+)$ and
$t_{L,+}=t(p_+,\kappa_+)$.
If $\kappa_-p_-(1-p_-)>1$, it also gives
$b_+=b(p_-,\kappa_-)$ and $t_{L,-}=t(p_-,\kappa_-)$.
Otherwise use $b_+=+\infty$, $t_{L,-}=0$.
For every possible stationary candidate, Lemma~\ref{lem:monotone}
gives $b>q$ and $b>0$, so replace $b_-$ by $\max\{0,b_-\}$.
A finite upper bound satisfying $b_+\le0$ or $b_++q_+\le0$
excludes a genuine candidate. Cutoff bounds may be intersected
with their support ranges.

\emph{Moments and comparison probabilities.}
For $j\ge0$, $E_j(g,l)$ decreases with the rate $g$ and
increases with the length $l$. These facts enclose $L_j,R_j$
for $j=0,1,2$ from their rate and length bounds. If $b_+=\infty$,
use zero as the lower bound for $L_j$.
Substitution into~\eqref{eq:certificate-moments} encloses $m,s^2$;
the denominator must have $Z_->0$.
Together with the cutoff bounds, this encloses
$\mathcal F=m-(t_R-t_L)/2$. If the enclosure excludes zero,
the box has no stationary candidate.

If $v_->0$ bounds $s^2$ below, then
\begin{equation}\label{eq:certificate-threshold-bound}
 \mathcal A\le a_+:=\frac{t_{L,+}+t_{R,+}}{2\sqrt{v_-}}.
\end{equation}
For either side, with length $l$, rate $g$ and cutoff $t$,
\begin{equation}\label{eq:certificate-outer-mass}
 \int_t^l e^{-gz}\,dz
 \le\int_{t_-}^{l_+}e^{-g_-z}\,dz
 =e^{-g_-t_-}E_0(g_-,l_+-t_-).
\end{equation}
Add the two upper bounds and divide by $Z_-$ to obtain
an upper bound $\beta_+$ for~\eqref{eq:certificate-tail}.
Since $B_5$ is nonincreasing, $\beta_+<B_5(a_+)$ proves the desired
strict comparison wherever $\mathcal F=0$.
The program may omit the positive parts in~\eqref{eq:fixed-competitors}:
the strict comparison with $\beta_+\ge0$ itself forces the
accepted competitor value to be positive.
These moment and mass bounds remain valid when $\omega_-=0$;
no finite upper bound for the left rate is assumed there.

\emph{A one-side Rolle test.}
Fix a candidate $(p,\kappa)$, put $r=1-p$, and, with $\kappa$
held fixed, define
\[
 N(\ell)=E_1(b(\ell,\kappa),\ell),\qquad
 J_Z(\ell)=2N(\ell)-Zt(\ell,\kappa),\qquad p\le\ell\le r.
\]
Here $Z$ is the candidate's normalizing mass
from~\eqref{eq:certificate-moments}, held fixed as $\ell$ varies.
The inequality $\ell(1-\ell)\ge pr$ keeps this path inside
the inverse domain.
The moment formula for $m$ gives
\begin{equation}\label{eq:rolle-stationarity}
 2Z\mathcal F(p,\kappa)=J_Z(r)-J_Z(p).
\end{equation}
Thus $\mathcal F=0$ with $p<r$ requires a zero of $J_Z'$ in $(p,r)$
by Rolle's theorem. With $b=b(\ell,\kappa)$, $t=t(\ell,\kappa)$,
$S,\eta$ from~\eqref{eq:side-auxiliary-quantities} for this side,
and $\omega_\ell=\kappa\ell(1-\ell)-1$, differentiation using
\eqref{eq:side-derivatives} gives
\begin{equation}\label{eq:rolle-derivative}
 J_Z'(\ell)=
 2\left\{\ell e^{-b\ell}
       +\frac{\omega_\ell t}{S}E_2(b,\ell)\right\}
 -Z\left(1+\frac{\omega_\ell}{\eta}\right).
\end{equation}
For a box, use the existing enclosure for its candidates' $Z$;
it is not recomputed along the length interval.
First check $\kappa_-\ell(1-\ell)>1$ at both ends of the
outward-rounded interval containing all paths $[p,1-p]$.
This suffices because $\ell(1-\ell)$ is concave.
Enclose the side inverses by their length and $\kappa$ corners,
without imposing $b+q>0$ along the path, and require $S_->0$.
The code splits the length interval at $1/2$ and at the midpoint
of each half. A common strict sign for~\eqref{eq:rolle-derivative}
on all four subintervals, uniformly over $\kappa$ and $Z$,
excludes $\mathcal F=0$ for every asymmetric candidate in the box.
Trying this test only when $p_-\ge0.48$ is a cost heuristic,
not a restriction on coverage.

\emph{Exhaustive coverage.}
Start with $[1/4,1/2]\times[0,1/3]$ in $(p,\omega)$,
enclosing the rational boundary $1/3$ outwards.
Accept only a proved rejection: impossible genuine concavity,
a strict sign for $\mathcal F$, a strict competitor comparison,
$q_-\ge60$, or the one-side Rolle test.
Every other box is bisected. The program splits $p$ when its
width is at least $1.5$ times the $\omega$ width, and otherwise
splits $\omega$. Children share their midpoint, so there are
no gaps. An undecided box at depth 90, or a box with no
representable interior midpoint, causes failure.
The completed run in Table~\ref{tab:counts} has no unresolved
boxes, proving the proposition on~\eqref{eq:certificate-rectangle}.
\end{proof}

\subsection{Arithmetic and verified inverse brackets}

The files \texttt{chebyshev-verifier.cpp} and \texttt{interval.hpp}
implement the enclosures with \texttt{long double} endpoints.
The program requires IEEE~754 arithmetic with at least 64
significand bits and gradual underflow, and sets rounding to nearest.
Every basic arithmetic result is widened using \texttt{nextafterl}.
Nonfinite or reversed interval endpoints are rejected.
Compilation must not enable fast-math or floating-point contraction.

For the exponential, binary range reduction gives $|z|\le1/8$.
The degree-18 Taylor polynomial is widened by $2\cdot10^{-30}$
before repeated squaring. For $\int_0^1u^je^{-zu}\,du$ with
$|z|\le1/2$, integrate the degree-18 series and widen by
$10^{-21}$; otherwise use integration by parts.
The allowances exceed the geometric bounds for the omitted terms.
Square-root endpoints are certified by outward-rounded squaring.

To invert a side of length $l$ at level $\kappa$, put
$M=\kappa B_0(l,g)$ for a trial rate $g$.
When $0<M<E_0(g,l)$, let $t_M$ be the unique solution of
$E_0(g,t_M)=M$.
For interval inputs $g\in[g_-,g_+]$, $M\in[M_-,M_+]$,
floating-point estimates propose $0\le L<U$.
The forward moment enclosures certify the bounds if
\begin{equation}\label{eq:forward-cutoff-tests}
 E_0(g_-,L)<M_-,\qquad E_0(g_+,U)>M_+.
\end{equation}
Monotonicity in the rate and cutoff then gives $L<t_M<U$
for every admissible input. The lower check at $L=0$ is
automatic when $M_->0$. A failed bracket is widened or
returned to subdivision.

At a scalar trial rate, Appendix~\ref{app:side-inverse}
locates it relative to the unique minimizing rate by the sign of
\begin{equation}\label{eq:certificate-inverse-residual}
 G(g)=E_1(g,t_M)-\kappa B_1(l,g).
\end{equation}
A negative sign places $g$ to the left and a positive sign
to the right. If $M>E_0(g,l)$, the trial is also to the right.
These tests include the finite right inverse at $\omega=0$.
Apply~\eqref{eq:forward-cutoff-tests} over the verified rate
bracket to enclose its cutoff.

Floating-point estimates only propose brackets. Both ends must
pass the interval sign tests before any inverse is used.
A failed inversion, a denominator containing zero, or any other
failed enclosure forces subdivision; none can certify rejection.

\subsection{Recorded verification and reproduction}

The run in Table~\ref{tab:counts} was reproduced on x86-64 Linux
with GCC~14.2.0 and a 64-bit \texttt{long double} significand.
Its complete output is recorded in \texttt{verification.txt}. Changing only the splitting factor from $1.5$ to $1$ gives $60101$ processed boxes and again zero unresolved boxes; that output is in \texttt{verification-alternate.txt}.
Both runs start from the full rectangle and use no precomputed
subdivisions or numerical witnesses.

In the directory containing the two source files, run
\begin{verbatim}
g++ -std=c++17 -O2 -fno-fast-math -ffp-contract=off \
    chebyshev-verifier.cpp -o chebyshev-verifier
./chebyshev-verifier
\end{verbatim}
Successful termination requires exit status zero and the final line
\begin{verbatim}
PASS: whole rectangle verified
\end{verbatim}
The output is supplied as \texttt{verification.txt}; file digests
for both source files and all other ancillary files are in
\texttt{SHA256SUMS}. No external numerical library is required.

\subsection{Other computational files}

The ancillary \texttt{README.txt} gives commands and dependencies for
reproducing the tables, figures, and supplementary formula and enclosure
checks. The data are supplied in \texttt{profile-values.csv},
\texttt{blending-values.json}, and \texttt{comparison-values.csv};
the four vector PDF figures are included.
These numerical illustrations and finite checks are separate from the
exhaustive proof certificate above. Raw supplementary interval endpoints
may vary in their last digits across mathematics libraries; forward
interval inequalities certify every accepted bracket.
The environment, source digests, and recorded verifier runs are documented
in \texttt{reproduction-summary.json} and \texttt{SHA256SUMS}.

\section*{Acknowledgments}

\textbf{Statement on AI use.} This work used AI assistance as follows. The two-sided inequality in Theorem~\ref{thm:main} originated as an unpublished conjecture of the authors in 2010. The authors had identified a reduction to a finite-dimensional optimization problem, and numerical experiments strongly suggested that its optimal value was $\max\{\phi(a),\Psi(a)\}$ for every $a\geq0$. Interval arithmetic appeared to offer a route to a rigorous proof, but initial implementations required prohibitively long running times. Attempts to overcome this difficulty using successive ChatGPT models, beginning with ChatGPT 5, were unsuccessful. ChatGPT 6 Astra Pro ultimately optimized an initial verification program sufficiently to make the computation feasible and carried it out. The numerical certificates were subsequently checked using ChatGPT 6.1 Sol. AI tools also assisted with language editing and presentation throughout the paper. The authors take full responsibility for all AI-assisted content.


\begin{thebibliography}{99}
\raggedright
\bibitem{bagnoli2005}
M.~Bagnoli and T.~Bergstrom,
Log-concave probability and its applications,
\emph{Economic Theory} \textbf{26} (2005), 445--469.
\href{https://doi.org/10.1007/s00199-004-0514-4}{doi:10.1007/s00199-004-0514-4}.

\bibitem{barlow1967}
R.~E. Barlow and A.~W. Marshall,
Bounds on interval probabilities for restricted families of distributions,
in \emph{Proceedings of the Fifth Berkeley Symposium on Mathematical
Statistics and Probability}, Vol.~III, University of California Press,
Berkeley, 1967, pp.~229--257.
\url{https://digicoll.lib.berkeley.edu/record/113111/files/math_s5_v3_article-14.pdf}.

\bibitem{barthe2003}
F.~Barthe and A.~Koldobsky,
Extremal slabs in the cube and the Laplace transform,
\emph{Adv. Math.} \textbf{174} (2003), 89--114.
\href{https://doi.org/10.1016/S0001-8708(02)00055-5}{doi:10.1016/S0001-8708(02)00055-5}.

\bibitem{bottomley2002}
H.~Bottomley,
More thoughts on a one tailed version of Chebyshev's inequality,
online note, 2001, revised March--November 2002; two-tailed section dated April 2002.
\url{http://www.se16.info/hgb/cheb2.htm}.
The note derives the one-sided unimodal inequality and states the two-sided formula with a proof sketch.

\bibitem{calafiore2006}
G.~C. Calafiore and L.~El~Ghaoui,
On distributionally robust chance-constrained linear programs,
\emph{J. Optim. Theory Appl.} \textbf{130} (2006), 1--22.
\href{https://doi.org/10.1007/s10957-006-9084-x}{doi:10.1007/s10957-006-9084-x}.

\bibitem{chu2026}
C.~W. Chu, H.~K. Ling, and C.~Yuan,
Nonparametric estimation for a log-concave distribution function with interval-censored data,
\emph{Electronic J. Statist.} \textbf{20} (2026), 2531--2585.
\href{https://doi.org/10.1214/26-EJS2540}{doi:10.1214/26-EJS2540}.
Preprint: \url{https://arxiv.org/abs/2411.19878}.

\bibitem{fgn2017}
F.~Faridafshin, B.~Grechuk, and A.~Naess,
Calculating exceedance probabilities using a distributionally robust method,
\emph{Structural Safety} \textbf{67} (2017), 132--141.
\href{https://doi.org/10.1016/j.strusafe.2017.02.003}{doi:10.1016/j.strusafe.2017.02.003}.

\bibitem{fradelizi1999}
M.~Fradelizi,
Hyperplane sections of convex bodies in isotropic position,
\emph{Beitr. Algebra Geom.} \textbf{40} (1999), 163--183.
\url{https://perso.math.u-pem.fr/fradelizi.matthieu/pdf/hyperplane.pdf}.

\bibitem{fg2004}
M.~Fradelizi and O.~Gu\'edon,
The extreme points of subsets of $s$-concave probabilities and a geometric
localization theorem,
\emph{Discrete Comput. Geom.} \textbf{31} (2004), 327--335.
\href{https://doi.org/10.1007/s00454-003-2868-y}{doi:10.1007/s00454-003-2868-y}.

\bibitem{fg2006}
M.~Fradelizi and O.~Gu\'edon,
A generalized localization theorem and geometric inequalities for convex bodies,
\emph{Adv. Math.} \textbf{204} (2006), 509--529.
\href{https://doi.org/10.1016/j.aim.2005.05.020}{doi:10.1016/j.aim.2005.05.020}.

\bibitem{gauss1823}
C.~F. Gauss,
\emph{Theoria combinationis observationum erroribus minimis obnoxiae},
Dieterich, G\"ottingen, 1823, Pars prior, \S\S9--10.
\url{https://gdz.sub.uni-goettingen.de/id/PPN601302672}.

\bibitem{goroncy2025}
A.~Goroncy and T.~Rychlik,
Bounds of expectations of order statistics for distributions possessing monotone reversed failure rates,
\emph{Metrika} \textbf{88} (2025), 551--575; first published online in 2024.
\href{https://doi.org/10.1007/s00184-024-00968-y}{doi:10.1007/s00184-024-00968-y}.

\bibitem{gmz2010}
B.~Grechuk, A.~Molyboha, and M.~Zabarankin,
Chebyshev inequalities with law-invariant deviation measures,
\emph{Probab. Engrg. Inform. Sci.} \textbf{24} (2010), 145--170.
\href{https://doi.org/10.1017/S0269964809990192}{doi:10.1017/S0269964809990192}.

\bibitem{henry2011}
Henry (H.~Bottomley),
Answer to ``Is there one-tailed version of Vysochanski\"i--Petunin
inequality, like Chebyshev?'',
\emph{Mathematics Stack Exchange}, 16 September 2011,
updated 24 April 2020.
\url{https://math.stackexchange.com/questions/64945/}.
The answer records the two-sided formula and links to the author's
earlier note, \emph{More thoughts on a one tailed version of Chebyshev\textquotesingle s inequality},
\url{http://www.se16.info/hgb/cheb2.htm}.

\bibitem{htw2025}
X.~He, T.~Tkocz, and K.~Wyczesany,
A sharp Gaussian tail bound for sums of uniforms,
\emph{Israel J. Math.} \textbf{269} (2025), no.~2, 985--1000.
\url{https://arxiv.org/abs/2305.06235v2}.
Section numbers refer to this preprint version.

\bibitem{ion2023}
R.~A. Ion, C.~A.~J. Klaassen, and E.~R. van den Heuvel,
Sharp inequalities of Bienaym\'e--Chebyshev and Gau\ss{} type for possibly
asymmetric intervals around the mean,
\emph{TEST} \textbf{32} (2023), 566--601.
\href{https://doi.org/10.1007/s11749-022-00844-9}{doi:10.1007/s11749-022-00844-9}.

\bibitem{karlin1963}
S.~Karlin and A.~Novikoff,
Generalized convex inequalities,
\emph{Pacific J. Math.} \textbf{13} (1963), 1251--1279.
\href{https://doi.org/10.2140/pjm.1963.13.1251}{doi:10.2140/pjm.1963.13.1251}.

\bibitem{khintchine1938}
A.~Ya. Khintchine,
On unimodal distributions,
\emph{Izv. Nauchno-Issled. Inst. Mat. Mekh. Tomsk. Gos. Univ.}
\textbf{2} (1938), 1--7 (in Russian).

\bibitem{lovasz2007}
L.~Lov\'asz and S.~Vempala,
The geometry of logconcave functions and sampling algorithms,
\emph{Random Structures Algorithms} \textbf{30} (2007), 307--358.
\href{https://doi.org/10.1002/rsa.20135}{doi:10.1002/rsa.20135}.
Author version: \url{https://faculty.cc.gatech.edu/~vempala/papers/logcon.pdf}; cited lemma numbers refer to that version.

\bibitem{lubin2016}
M.~Lubin, D.~Bienstock, and J.~P. Vielma,
Two-sided linear chance constraints and extensions,
arXiv:1507.01995v2 (27 February 2016).
\url{https://arxiv.org/abs/1507.01995v2}.

\bibitem{mnr2026}
J.~Melbourne, P.~Nayar, and C.~Roberto,
Minimum entropy of a log-concave variable with fixed variance,
\emph{Probab. Theory Related Fields} \textbf{194} (2026), 2173--2191.
\href{https://doi.org/10.1007/s00440-025-01431-3}{doi:10.1007/s00440-025-01431-3}.

\bibitem{mercadier2021}
M.~Mercadier and F.~Strobel,
A one-sided Vysochanskii--Petunin inequality with financial applications,
\emph{European J. Oper. Res.} \textbf{295} (2021), 374--377.
\href{https://doi.org/10.1016/j.ejor.2021.02.041}{doi:10.1016/j.ejor.2021.02.041}.

\bibitem{pathiranage2026}
I.~Hewa Pathiranage and A.~Neumann,
Chance-Constrained Bi-Objective Evolutionary Optimization for the Open-Pit Mining Operational Planning Problem,
arXiv:2610.04227v1 (3 October 2026).
\url{https://arxiv.org/abs/2610.04227v1}.

\bibitem{pinelis2026}
I.~Pinelis,
Exact bounds on the distribution function of isotropic log-concave distributions,
arXiv:2610.10289v3 (9 October 2026).
\url{https://arxiv.org/abs/2610.10289v3}.
Theorem and equation numbers cited here refer to this version's PDF.

\bibitem{pinelis2026nearmean}
I.~Pinelis,
One-sided concentration near the mean of log-concave distributions,
\emph{Math. Inequal. Appl.} \textbf{29} (2026), no.~2, 157--167.
\href{https://doi.org/10.7153/mia-2026-29-09}{doi:10.7153/mia-2026-29-09}.
Preprint: \url{https://arxiv.org/abs/2602.06804}.

\bibitem{prekopa1973}
A.~Pr\'ekopa,
On logarithmic concave measures and functions,
\emph{Acta Sci. Math. (Szeged)} \textbf{34} (1973), 335--343.
\url{https://acta.bibl.u-szeged.hu/14411/}.

\bibitem{rychlik2003}
T.~Rychlik,
Sharp mean-variance inequalities for quantiles of distributions determined by convex and star orders,
\emph{Theory Probab. Appl.} \textbf{47} (2003), 269--285;
original publication, \emph{Teor. Veroyatnost. i Primenen.} \textbf{47} (2002), 320--338.
\href{https://doi.org/10.1137/S0040585X97979664}{doi:10.1137/S0040585X97979664}.
Original full text: \url{https://www.mathnet.ru/eng/tvp3650}.

\bibitem{saumard2014}
A.~Saumard and J.~A. Wellner,
Log-concavity and strong log-concavity: a review,
\emph{Statistics Surveys} \textbf{8} (2014), 45--114.
\href{https://doi.org/10.1214/14-SS107}{doi:10.1214/14-SS107}.

\bibitem{selberg1940}
H.~L. Selberg,
Zwei Ungleichungen zur Erg\"anzung des Tchebycheffschen Lemmas,
\emph{Skand. Aktuarietidskr.} \textbf{1940} (1940), 121--125.
\href{https://doi.org/10.1080/03461238.1940.10404804}{doi:10.1080/03461238.1940.10404804}.

\bibitem{sengupta1999}
D.~Sengupta and A.~K. Nanda,
Log-concave and concave distributions in reliability,
\emph{Naval Res. Logist.} \textbf{46} (1999), 419--433.
\href{https://doi.org/10.1002/(SICI)1520-6750(199906)46:4<419::AID-NAV5>3.0.CO;2-B}{doi:10.1002/(SICI)1520-6750(199906)46:4\textless419::AID-NAV5\textgreater3.0.CO;2-B}.

\bibitem{vanparys2016}
B.~P.~G. Van~Parys, P.~J. Goulart, and D.~Kuhn,
Generalized Gauss inequalities via semidefinite programming,
\emph{Math. Program.} \textbf{156} (2016), 271--302.
\href{https://doi.org/10.1007/s10107-015-0878-1}{doi:10.1007/s10107-015-0878-1}.

\bibitem{vp1979}
D.~F. Vyso\v{c}anski\u\i{} and Yu.~I. Petunin,
Proof of the $3\sigma$ rule for unimodal distributions,
\emph{Teor. Veroyatnost. i Mat. Statist.} \textbf{21} (1979), 23--35;
English translation, \emph{Theory Probab. Math. Statist.}
\textbf{21} (1980), 25--36.

\bibitem{xie2018}
W.~Xie and S.~Ahmed,
Distributionally robust chance constrained optimal power flow with renewables: A conic reformulation,
\emph{IEEE Trans. Power Syst.} \textbf{33} (2018), 1860--1867.
\href{https://doi.org/10.1109/TPWRS.2017.2725581}{doi:10.1109/TPWRS.2017.2725581}.

\bibitem{yang2023}
Y.~Yang,
Optimal blending under general uncertainties: A chance-constrained programming approach,
\emph{Computers \& Chemical Engineering} \textbf{171} (2023), 108170.
\href{https://doi.org/10.1016/j.compchemeng.2023.108170}{doi:10.1016/j.compchemeng.2023.108170}.

\end{thebibliography}
\end{document}